\documentclass[10pt, a4paper]{amsart}

\usepackage{mathtools}
\usepackage{hyperref}
\hypersetup{
	colorlinks=true,
	linkcolor=blue,
	filecolor=blue,      
	urlcolor=blue,
	citecolor=blue,
}
\usepackage{amsmath}
\usepackage{amsthm}
\usepackage{amssymb}
\usepackage[matha,mathx]{mathabx} 
\usepackage[svgnames]{xcolor}
\usepackage{tikz}
\usepackage{tikz-cd}
\usepackage{subcaption}
\usepackage{url}
\usepackage{stmaryrd}
\usepackage{bbm}
\usepackage{bm}
\usepackage{longtable}
\usepackage{tikz-qtree}
\usepackage{mathrsfs}
\usepackage{enumitem}
\usepackage{appendix}

\usetikzlibrary{arrows, backgrounds, calc, positioning}

\newtheorem{thm}{Theorem}[section]

\makeatletter
\let\c@equation\c@thm
\let\c@figure\c@thm
\let\c@table\c@thm
\makeatother

\newtheorem{thmabc}{Theorem}

\newtheorem*{thm*}{Theorem}
\newtheorem*{con*}{Conjecture}
\newtheorem{lem}[thm]{Lemma}

\newtheorem{prop}[thm]{Proposition}
\newtheorem{cor}[thm]{Corollary}

\newtheorem{conj}[thm]{Conjecture}

\theoremstyle{definition}
\newtheorem{defn}[thm]{Definition}
\newtheorem{remark}[thm]{Remark}
\newtheorem{ex}[thm]{Example}

\DeclareMathOperator{\Spec}{Spec}

\DeclareMathOperator{\Gr}{Gr}

\DeclareMathOperator{\id}{id}

\DeclareMathOperator{\maj}{maj}

\DeclareMathOperator{\rk}{rank}
\DeclareMathOperator{\End}{End}
\DeclareMathOperator{\Hom}{Hom}

\newcommand{\localplain}[3]{\zeta_{#1,#2,#3}}
\newcommand{\topplain}[2]{\mathrm{Z}_{#1,#2}}
\newcommand{\redplain}[2]{\mathrm{R}_{#1,#2}}
\newcommand{\Igusaplain}[2]{\mathrm{I}_{#1,#2}}
\newcommand{\Igusatopplain}[2]{\mathrm{I}_{#1,#2}^\textup{top}}

\newcommand{\zf}[3]{\localplain{#1}{#2}{#3}(\bfs)}        
\newcommand{\zc}[3]{\localplain{#1}{#2}{#3}(s)}           
\newcommand{\zftop}[2]{\topplain{#1}{#2}(\bfs)}           
\newcommand{\zctop}[2]{\topplain{#1}{#2}(s)}              
\newcommand{\zfred}[2]{\redplain{#1}{#2}(\bft)}           
\newcommand{\zcred}[2]{\redplain{#1}{#2}(t)}              
\newcommand{\PI}[2]{\Igusaplain{#1}{#2}(Y, \bm{T})}       
\newcommand{\PItop}[2]{\Igusatopplain{#1}{#2}(\bm{T})} 

\newcommand{\bfs}{\bm{s}}
\newcommand{\bft}{\bm{t}}

\newcommand{\N}{\mathbb{N}}

\newcommand{\Q}{\mathbb{Q}}
\newcommand{\R}{\mathbb{R}}
\newcommand{\F}{\mathbb{F}}
\newcommand{\Z}{\mathbb{Z}}
\newcommand{\C}{\mathbb{C}}
\renewcommand{\phi}{\varphi}

\renewcommand{\leq}{\leqslant}
\renewcommand{\geq}{\geqslant}

\renewcommand{\epsilon}{\varepsilon}

\newcommand{\lri}{\mathfrak{o}}

\newcommand{\define}[1]{\textbf{\textit{#1}}}

\newcommand{\quiv}{\mathsf{Q}}
\newcommand{\head}{\mathsf{h}}
\newcommand{\tail}{\mathsf{t}}

\newcommand{\neigh}[2]{n_{#1}(#2)}
\newcommand{\multichains}{\Delta'}

\def \mcO {\mathcal{O}}
\def \mcP {\mathcal{P}}

\def \Gri {\mathcal{O}}

\def \Z {\mathbb{Z}}

\def \Q {\mathbb{Q}}

\def \N {\mathbb{N}}
\def \mfp {\mathfrak{p}}

\allowdisplaybreaks

\title[Integral representation zeta functions of forest quivers]{Strong
  uniformity of integral representation zeta functions of forest quivers}

\author{Seungjai Lee}
\author{Joshua Maglione}
\author{Christopher Voll}

\address{Department of Mathematics, Incheon National University, Incheon 22012, South Korea}

\email{seungjai.lee@inu.ac.kr}

\address{School of Mathematical and Statistical Sciences, University of Galway, Ireland.}

\email{joshua.maglione@universityofgalway.ie}

\address{Fakult\"at f\"ur Mathematik, Universit\"at Bielefeld, D-33501
	Bielefeld, Germany}

\email{C.Voll.98@cantab.net}



\begin{document}

\begin{abstract}
  We compute integral representation zeta functions of forest quivers,
  i.e.\ quivers whose underlying undirected graphs are forests,
  defined over global and local number rings. We prove that global
  such zeta functions are strongly uniform: their local Euler factors
  are given by a single rational function, independent of the
  place. This rational function, which we call the forest $P$-Igusa
  function, is given by the combinatorics of the quiver.  Using results by F\'eray--Reiner and Stanley, we show that
  the reduced zeta functions exhibit non-negativity in their
  numerators and affirm the Hilbert Series Conjecture in our
  context. Additionally, we prove that the topological and reduced
  zeta functions coincide at a special value, namely the volume of an
  order polytope of a poset, affirming that they satisfy the
  Coincidence Conjecture.
\end{abstract}

\date{\today} \maketitle

\thispagestyle{empty}

\section{Introduction and main results}

We start by recalling some general basic terminology about integral quiver
representations and their global and local zeta functions. We then lay out
the class of quivers we focus on for the rest of the paper---namely forest
quivers, whose underlying graphs are forests---, and the rational generating
functions that allow us to describe their local representation zeta functions
explicitly, namely forest $P$-Igusa functions associated with certain finite
posets. Passing to topological and reduced representation zeta functions allows
us to make connections with classical combinatorial concepts and results,
including $P$-partitions, non-negativity, and volumes of polytopes. The latter
arises---seemingly as a coincidence---as a shared residue by both zeta
functions.

\subsection{Quiver representation zeta functions}\label{subsec:quiv}
 
A quiver $\quiv$ comprises a set $Q_0$ of vertices and a set $Q_1$ of arrows. A
representation $\Lambda$ of $\quiv$ over a commutative ring $R$ assigns to each
vertex $i\in Q_0$ an $R$-module $\Lambda_i$ and to each arrow $(i\to j) \in Q_1$
an $R$-module homomorphism $\Lambda_i\to \Lambda_j$. A subrepresentation
$\Lambda'$ of $\Lambda$ is a representation of $\quiv$ through submodules and
morphisms that are compatible with inclusions. The index of $\Lambda'$ in
$\Lambda$ is the product of all indices $|\Lambda_i : \Lambda_i'|$ over all
vertices~$i\in Q_0$.

In the case that $R$ is a field, understanding and enumerating the
subrepresentations of a quiver representation is connected to the classical
problem of enumerating rational points over algebraic
varieties~\cite{CR/08,IEFR/21}. Indeed, the quiver Grassmannians of a quiver
representation over a field are projective schemes whose rational points
parametrize subrepresentations of prescribed dimensions; see
Section~\ref{subsec:rigid-id-thick}. Conversely, every projective variety is a
quiver Grassmannian; cf.~\cite{R/13}.

In the case that $R$ is an arbitrary commutative ring, let
$\bfs = (s_i)_{i\in Q_0}$ be variables. The \define{fine representation zeta
  function} associated with $\Lambda$ is the formal multivariate Dirichlet
generating series
\begin{align*}
	\zeta_{\Lambda}(\bfs) &= \sum_{\Lambda'}\prod_{i\in Q_0} |\Lambda_i:\Lambda'_i|^{-s_i},
\end{align*}
where the sum runs over all subrepresentations $\Lambda'$ of finite index in
$\Lambda$. Substituting $s_i=s$ for all $i$ yields the \define{representation
zeta function} associated with~$\Lambda$ in a single variable~$s$. We omit
``fine'' when the context is clear.

\subsubsection{Euler products and strong uniformity}
Our primary interest is in the case when $R = \Gri$ is a global number ring,
i.e.\ the ring of integers of a number field. In this case, quiver
representation zeta functions satisfy Euler product decompositions. Indeed,
the profinite completion $\widehat{\mcO}$ of $\mcO$ satisfies
$\widehat{\mcO} \cong \prod_{\mfp} \mcO_\mfp$, where $\mfp$ ranges over the
non-zero prime ideals of $\mcO$ and $\mcO_\mfp$ is the local ring obtained by
completing $\mcO$ at~$\mfp$. For each $\mfp$, we denote by $\Lambda_\mfp$ the
$\Gri_\mfp$-representation of $\quiv$ obtained from~$\Lambda$ by base
extension to~$\Gri_\mfp$. The Chinese Remainder Theorem implies the Euler
product
\begin{equation}\label{equ:euler}
	\zeta_{\Lambda}(\bfs) = \prod_{\mfp} \zeta_{\Lambda_\mfp}(\bfs).
\end{equation}
Deep general results show that the Euler factors
$\zeta_{\Lambda_\mfp}(\bfs)$ are rational functions in variables
$q_{\mfp}^{-s_i}$, where $q_{\mfp}$ is the residue field cardinality
of the local ring $\mcO_\mfp$; cf.~\cite{Igusa/74,dSG/00}. One of the
main accomplishments of the present paper is to show that the global
representation zeta functions associated with a specific family of
quiver representations are \emph{strongly uniform}, i.e.\ given by a
single rational function in the $q_\mfp^{-s_i}$ whose coefficients are
polynomials in $q_\mfp$ with universal coefficients;
cf.\ Theorem~\ref{thmabc:global-submodule}. This form of dependence on
$\mfp$ may be seen as highly regular: examples of non-uniform
behaviour abound; see, for instance, \cite[Prop.~3.13]{LV/23} for a
non-uniform zeta function attached to an integral representation of
the Kronecker quiver~$\mathsf{K}_2$~($\bullet \rightrightarrows
\bullet$).

\subsubsection{Id-thick representations of forest quivers}
\label{subsubsec:rep.from.pos}

Given a quiver~ $\quiv$, a commutative ring~$R$,
and~$n\in\N=\{1,2,\dots\}$, we define the \define{$R^n$-id-thick}
representation $\Lambda$ of $\quiv$ over $R$ by setting $\Lambda_i=
R^n$ for all $i\in Q_0$ and each map to the identity for each arrow in
$Q_1$.  In focusing on these representations, we lose nothing by
assuming that the directed graph underlying $\quiv$ is the Hasse
diagram of a finite poset~$P$. Indeed, recall that\ $y\in P$ covers
$x\in P$ if $x\leq_P z \leq_P y$ implies $z\in \{x,y\}$.  The Hasse
diagram of $P$ is the directed graph with vertices $P$ and edges
$x \to y$, where $y$ covers $x$. Hasse diagrams of finite posets are
directed acyclic graphs. We write~$\quiv = \quiv(P)$ for the quiver
obtained from the Hasse diagram of~$P$.

We concentrate on zeta functions associated with id-thick representations of
quivers associated with a special class of finite posets: we call a poset $P$ a
\define{graphical forest poset} if the underlying undirected Hasse diagram of
$P$ is a forest. (In contrast, a \emph{forest poset} is a finite poset where
each element is covered by at most one other element or, equivalently the Hasse
diagram is a \emph{rooted} forest; see, for example,~\cite{BW/91}
and~\cite{FR/12}. Thus, all forest posets are graphical forest posets, but
the converse fails.) A \define{forest quiver} is a quiver of the form $\quiv =
\quiv(P)$ for some graphical forest poset~$P$. Write $P(\quiv)$ for the
associated poset of such a quiver and 
$$\zf{\quiv}{n}{R} = \zeta_{\Lambda}(\bm{s}),$$ 
where $\Lambda$ is the
$R^n$-id-thick representation of~$\quiv$.

\begin{thmabc}\label{thmabc:global-submodule}
	Let $\quiv$ be a forest quiver and $\bm{X}=(X_i)_{i\in Q_0}$  and $Y$ variables. There exists a $W_{\quiv,
	n}\in \Q[Y](\bm{X})$ such that, for any global number ring~$\mcO$,
	\begin{align*}
		\zf{\quiv}{n}{\mcO}
		&= \prod_{\mfp} W_{\quiv, n}\left(q_{\mfp},
		(q_{\mfp}^{-s_i})_{i\in Q_0}\right),
	\end{align*}
	the product ranging over all non-zero prime ideals $\mfp$ of~$\Gri$.
\end{thmabc}

In Theorem~\ref{thmabc:id-thick} we give explicit combinatorial formulae for
the multivariate rational functions $W_{\quiv,n}$ from
Theorem~\ref{thmabc:global-submodule} in terms of the newly defined forest
$P$-Igusa functions associated with the poset $P=P(\quiv)$.  They give the
local zeta function of graphical forest posets $\zf{\quiv}{n}{\lri}$ over
arbitrary compact discrete valuation rings (cDVR) $R=\lri$, including those of
positive characteristic.  Forest $P$-Igusa functions interpolate between
well-known generating functions from the theory of $P$-partitions
(see~\eqref{eqn:fund.P.part}) and lattice enumeration; see
Section~\ref{sec:connections}.

\subsection{Forest $P$-Igusa functions}

With the local and topological \emph{forest $P$-Igusa functions} of
Definition~\ref{def:P-Igusa}, we introduce the central protagonists of the
present paper. To set the scene, we establish some notation. Throughout we
assume $P$ to be a graphical forest poset.

We define a poset structure on $\N_0^P$, with $\N_0=\N\cup\{0\}$, as follows: for all $a,b\in \N_0^P$,
write $a\trianglelefteq b$ if $a_x\geq b_x$ for all $x\in P$. For $n\in \N$,
we define the subposet
\begin{align*}
	L(P, n) &= \left\{ v \in [n]_0^P\setminus\{(0,0,\dots, 0)\} ~\middle|~ \forall x, y\in P,\ x\leq_P y \implies v_x \geq v_y \right\} \subseteq \N_0^P
\end{align*}
of $P$-partitions bounded by~$n$, where $[n]=\{1,2,\dots, n\}$ and
$[n]_0=[n]\cup\{0\}$. The set $L_0(P,n) := L(P,n)\cup \{(0,\dots,0)\}$ naturally
embeds into~$\R^P$. The convex hull of $L_0(P,n)\subset \R^P$ is the $n$th
dilate of the order polytope associated with $P$. We denote by $\Delta(P)$ the
set of chains (i.e.\ totally ordered subsets) of the poset $P$.

Given $C\in \Delta(L(P, n))$, we define in Section~\ref{subsec:local} a polynomial
$\Phi_C(Y)\in \Z[Y]$; see~\eqref{eqn:Gamma} and~\eqref{eqn:Phi-is-Gamma}.  When
evaluated at $Y=q$, it yields the number of $\F_q$-rational points of a quiver
Grassmannian depending on $C$. As a product of $Y$-binomial coefficients it has
non-negative coefficients.

\begin{defn}\label{def:P-Igusa} 
  Let $P$ be a graphical forest poset and $\bm{T}=(T_v)_{v\in L(P,n)}$ variables.
	\begin{enumerate}
		\item The \define{forest $P$-Igusa function of degree $n$} is
		\begin{align*}
			\PI{P}{n} &= \sum_{C \in \Delta(L(P, n))} \Phi_{C}(Y) \prod_{v\in C} \dfrac{T_v}{1 - T_v} \in \Q[Y](\bm{T}).
		\end{align*}
		\item The \define{topological forest $P$-Igusa function of degree $n$}
		is
		\begin{align*}
			\PItop{P}{n} &= \sum_{\substack{C \in \Delta(L(P, n)) \\ C~\mathrm{maximal}}}   \dfrac{\Phi_{C}(1)}{\prod_{v\in C}T_v}  \in \Q(\bm{T}).
		\end{align*}
	\end{enumerate}
\end{defn}

Recall that the \define{Euler--Ringel bilinear form}
$\langle\cdot,\cdot\rangle_{\quiv} : \Z^{Q_0}\times \Z^{Q_0} \to \Z $
of a quiver $\quiv$ is given by
\begin{align}\label{equ:euler-ringel}
	\langle u,v\rangle_{\quiv} &= \sum_{k\in Q_0} u_kv_k - \sum_{(i\to j)\in Q_1} u_{i}v_{j}. 
\end{align}
In places, we let $n$ denote the all-$n$ vector~$(n,\dots,n)$.

\begin{thmabc}\label{thmabc:id-thick}
  Let $\quiv = \quiv(P)$ be a forest quiver. For all cDVRs $\lri$ with residue
  field cardinality~$q$, we have
	\begin{align*}
		\zf{\quiv}{n}{\lri} &= \Igusaplain{P}{n}\left(q^{-1}, \left(q^{\langle n-v,v\rangle_{\quiv} - v\cdot \bm{s}}\right)_{v\in L(P,n)}\right) . 
	\end{align*}
\end{thmabc}

\begin{remark}
  Id-thick representations of forest quivers are \emph{rigid}
  (Lem\-ma~\ref{lem:rigid}), so Theorem~\ref{thmabc:id-thick} pertains to a
  class of rigid representations. However, our method of proof requires
  working with non-rigid representations. Their defining $\Z$-schemes are
  still smooth, projective, and strongly polynomial-count; cf.\
  Proposition~\ref{prop:smooth-example} and Remark~\ref{rem:Euler-char}.  We
  find it natural to ask whether arbitrary rigid representations have strongly
  uniform subrepresentation zeta functions and, in case they do not, how far
  from strongly uniform they are.
\end{remark}

\begin{ex}
	Consider the following $\mathsf{E}_8$ quiver $\quiv$:
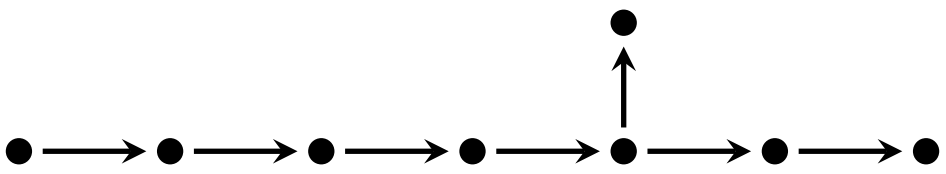
	\begin{center}
		\begin{tikzpicture}
			\node[circle, fill=black, inner sep=1.75pt, outer sep=2pt] (p1) at (0,0) {};
			\node[circle, fill=black, inner sep=1.75pt, outer sep=2pt] (p2) at (-1,0) {};
			\node[circle, fill=black, inner sep=1.75pt, outer sep=2pt] (p3) at (1,0) {};
			\node[circle, fill=black, inner sep=1.75pt, outer sep=2pt] (p4) at (2,0) {};
			\node[circle, fill=black, inner sep=1.75pt, outer sep=2pt] (p5) at (3,0) {};
			\node[circle, fill=black, inner sep=1.75pt, outer sep=2pt] (p6) at (4,0) {};
			\node[circle, fill=black, inner sep=1.75pt, outer sep=2pt] (p7) at (5,0) {};
			\node[circle, fill=black, inner sep=1.75pt, outer sep=2pt] (p8) at (3,0.85) {};
			
			\draw[-stealth, line width=1pt] (p2) -- (p1);
			\draw[-stealth, line width=1pt] (p1) -- (p3);
			\draw[-stealth, line width=1pt] (p3) -- (p4);
			\draw[-stealth, line width=1pt] (p4) -- (p5);
			\draw[-stealth, line width=1pt] (p5) -- (p6);
			\draw[-stealth, line width=1pt] (p6) -- (p7);
			\draw[-stealth, line width=1pt] (p5) -- (p8);
		\end{tikzpicture}
	\end{center}
	For $n=2$, its local representation zeta function is, with $t=q^{-s}$, 
	{\small
	\begin{align*}
		\zc{\quiv}{2}{\lri} &= \dfrac{1 + t^{6} + t^{7} - qt^{12}(1 + t^{1} + t^{2} + t^{6} + t^{7} + t^{8} + t^{9} - t^{14}) + q^{2}t^{25}(1 + t^{1} + t^{2})}{(1 - qt^6)(1 - qt^7)\prod_{i=1}^8(1 - t^i)(1 - qt^{i})} . 
	\end{align*}}
	
	\noindent 
	In contrast, the local representation zeta function of its dual
	$\quiv^{\circ}$ (i.e.\ with the arrows reversed) is far simpler:
	\begin{align*}
		\zc{\quiv^{\circ}}{2}{\lri} &= \dfrac{1}{{(1 - t)(1 - qt)\prod_{i=1}^8(1 - t^i)(1 - qt^{i})}}, 
	\end{align*}
	which is explained by Proposition~\ref{prop:forest}. This and many other
	examples are available on our online, interactive database:
	\begin{center}
		\url{https://joshmaglione.com/IdThickApp}
	\end{center}
\end{ex}

\subsection{Topological and reduced zeta functions}

Questions about the (strong) uniformity of systems of local zeta functions such
as the factors in Euler products of the form~\eqref{equ:euler} ask how the
factors vary with the prime ideal~$\mfp$. \emph{Topological} and \emph{reduced
zeta functions}, in contrast, address how these rational functions behave ``in
the limit $\mfp\rightarrow1$''. We refer to~\cite{DL:top-zf}
and~\cite{Rossmann:top-zf} for the definition of a topological zeta function and
to~\cite{Evseev/09} for reduced zeta functions.

In general, care is needed to ensure that a topological zeta function is
non-zero; see~\cite[Sec.~8.3]{Rossmann:top-zf}. For representation zeta
functions associated with id-thick representations of forest quivers this is
unproblematic by~Theorem~\ref{thmabc:id-thick}. Indeed, by
Lemma~\ref{lem:graded}, the (\define{fine}) \define{topological zeta function}
$\zftop{\quiv}{n}$ of degree $n$ associated with a forest quiver $\quiv$
on $m$ vertices arises as the constant term of the $(q-1)$-expansion of
$(1-q^{-1})^{mn}\zf{\quiv}{n}{\lri}$.

\begin{thmabc}\label{thmabc:topo}
  Let $\quiv = \quiv(P)$ be a forest quiver on $m$ vertices. We have
	\begin{align*}
		\zftop{\quiv}{n} &= \Igusatopplain{P}{n}
		\left((v \cdot \bm{s} - \langle n-v,v\rangle_{\quiv})_{v\in
			L(P,n)}\right).
	\end{align*}
	Moreover, the total degree of $\bfs$ in $\zftop{\quiv}{n}$ is $-mn$.
\end{thmabc}

Theorem~\ref{thmabc:topo} confirms a conjecture of Rossmann in the
relevant special cases. He conjectured that the degree of the
topological submodule zeta function associated with an $\lri$-algebra,
which is isomorphic to $\lri^d$ as $\lri$-modules, is $-d$;
cf.~\cite[Sec.~8.3]{Rossmann:top-zf}.

The explicit combinatorial description of the forest $P$-Igusa functions
$\PI{P}{n}$ also allows for a likewise explicit combinatorial formulation of the
reduced zeta functions in variables $\bft = (t_i)_{i\in Q_0}$. Owing to the
strong uniformity established by Theorem~\ref{thmabc:global-submodule}, we
obtain the (\define{fine}) \define{reduced zeta functions} by setting $q=1$ and
$q^{-s_i}=t_i$ in the formulae in Theorem~\ref{thmabc:id-thick}: writing
$\bm{t}^{v} = \prod_{x\in P}t_x^{v_x}$ for $v\in \N_0^P$, set
\begin{align*}
	\zfred{\quiv}{n} &= \Igusaplain{P}{n}\left(1, (\bm{t}^v)_{v\in L(P,n)}\right) \in \Q(\bft).
\end{align*}
These reduced zeta functions can be viewed as $\mathbb{F}_1$-versions of the
local representation zeta functions which are the object of
Theorem~\ref{thmabc:id-thick}; see
\cite[Sec.~4]{Lorscheid/16},~\cite{Szczesny/12}, and
Remark~\ref{rem:Euler-char}.

\subsection{$P$-partitions, non-negativity, and volumes of polytopes} 
\label{subsubsec:P-part.gen}

Remarkably, it is the theory of $P$-partitions that explains much of the
combinatorial properties of the various zeta functions we consider. The
\define{fundamental $P$-partition generating function} is
\begin{align}\label{eqn:fund.P.part}
	\mathrm{F}_P(\bm{t}) &= \sum_{\sigma}\bm{t}^{\sigma}, 
\end{align}
where the sum runs over all $P$-partitions $\sigma : P \to \N_0$.

We set $\mathrm{G}_P(t) = \mathrm{F}_P((t)_{x\in P})$.
By identifying $P$ with $[m]$ through a natural labeling, i.e.\ $i<_{P}j$
implies $i<j$, it follows from~\cite[Thm.~3.15.7]{Stanley:Vol1} that
\begin{align}\label{eqn:G-fundamental}
	\mathrm{G}_P(t) &= \frac{\sum_{w \in
			\mathbb{L}(P)}t^{\maj(w)}}{\prod_{i=1}^{m}(1-t^i)},
\end{align}
where $\mathbb{L}(P)\subseteq S_m$ is the set of linear extensions of $P$ and
$\maj(w)$ denotes the major index of a permutation $w\in S_m$. In particular,
$\mathrm{G}_P(t)$ has a pole at $t=1$ of degree~$m$. Setting $e(P) =
\#\mathbb{L}(P)$, the associated residue is
\begin{align}\label{equ:vol}
	\lim_{t\to 1}(1 - t)^{m} \mathrm{G}_P(t) = \dfrac{e(P)}{m!},
\end{align}
which is the volume of both the order and chain polytopes of~$P$
by~\cite[Cor.~4.2]{Stanley/86}.

\begin{thmabc}\label{thmabc:redu}
	Let $\quiv=\quiv(P)$ be a forest quiver. We have
	\begin{align*}
		\zfred{\quiv}{n} &= \mathrm{F}_P(\bm{t})^n .
	\end{align*}
\end{thmabc}

\begin{remark}
	The fundamental generating function $\mathrm{F}_P(\bm{t})$ associated with
	$P$ is known to be a quasi-symmetric
	function~\cite[Sec.~17.9]{Stanley:Vol2}, and Theorem~\ref{thmabc:redu}
	provides yet another connection to the theory of quasi-symmetric functions.
	Quasi-symmetric functions are also at the heart of a combinatorial
	coarsening of the flag Hilbert--Poincar\'e series~\cite[Sec.~3]{DBMS/25},
	which is intimately connected with Igusa local zeta functions and motivic
	zeta functions~\cite{MV:fHP}. Furthermore, quasi-symmetric functions were
	used recently to compute Hadamard products of ask zeta
	functions~\cite[Sec.~5]{CMR/25}. 
\end{remark}

\subsubsection{The Hilbert Series Conjecture}

We show that the topological and reduced zeta functions satisfy
properties conjectured of
other, similarly-defined zeta functions.

The Hilbert Series Conjecture, posed by the third
author~\cite[p.~2107]{RossmannMFO}, asserts that there is a natural family of
finite-dimensional graded Gorenstein algebras associated with finitely generated
nilpotent algebras such that the reduced subalgebra zeta functions of the latter
equal the Hilbert series of the former. If the conjecture were relaxed to graded
Cohen--Macaulay algebras, then they would have to be Gorenstein
by~\cite[Thm.~A]{Voll/10} and~\cite[Thm.~12.7]{Stanley:commutative}. In our
context, we know that the local representation zeta functions of quivers do not
necessarily satisfy the functional equation~\cite[Thm.~1.7]{LV/23}, so the
analogous conjecture asks for a family of graded Cohen--Macaulay algebras. A
necessary condition for this is that the reduced zeta functions admit a
numerator polynomial with non-negative integer coefficients, which is what the
following corollary shows about the reduced zeta functions $\zcred{\quiv}{n}$.

Let $P^{(n)}$ be the $n$-fold disjoint union of $P$. The disjoint
union operation on posets has the effect of multiplication on the
fundamental generating functions, after possibly specializing the
variables. Indeed, a specialization of $\mathrm{F}_{P^{(n)}}(\bm{t})$
yields~$\mathrm{F}_{P}(\bm{t})^n$. The following is a corollary of
Theorem~\ref{thmabc:redu} and~\eqref{eqn:G-fundamental}.

\begin{cor}\label{cor:nonnegativity}
	Let $\quiv=\quiv(P)$ be a forest quiver with $m$ vertices. We have
	\begin{align*}
		\zcred{\quiv}{n} &= \left(\dfrac{\sum_{w\in \mathbb{L}(P)} t^{\mathrm{maj}(w)}}{\prod_{i=1}^{m}(1 - t^i)}\right)^n = \dfrac{\sum_{w\in \mathbb{L}(P^{(n)})} t^{\mathrm{maj}(w)}}{\prod_{i=1}^{mn}(1 - t^i)}.
	\end{align*}
\end{cor}

We note that F\'eray--Reiner construct families of $\N^n$-graded Cohen--Macaulay
algebras associated with posets whose Hilbert series are given by
$\mathrm{F}_P(\bm{t})$; see~\cite[Cor.~5.3~(iii)]{FR/12}.  In
particular, their construction provides a natural family of graded
Cohen--Macaulay algebras for the representation zeta functions
considered here.

\subsubsection{The Coincidence Conjecture}

Both the topological and reduced zeta functions are specializations of the local
zeta function as ``$\mfp\to 1$'', but they appear to be significantly different
from each other. The degree-statement of Theorem~\ref{thmabc:topo} implies that
$\lim_{s\to 0}s^{-mn}\topplain{\quiv}{n}(s^{-1})\in \Q^{\times}$. Similarly,
Corollary~\ref{cor:nonnegativity} implies the analogous limit for the reduced
zeta function: $\lim_{t\to 1}(1 - t)^{mn} \zcred{\quiv}{n}\in\Q^{\times}$. The
Coincidence Conjecture of Rossmann, stated in~\cite[p.~2107]{RossmannMFO} in the
context of subalgebra zeta functions, asserts that these values are the same.
See also~\cite[Conj.~6.7]{LV/18}. The following theorem affirms the Coincidence
Conjecture in our context. In addition, we show that the common value is the
volume of the order polytope of~$P^{(n)}$, the $n$th power of the volume of the
order polytope of $P$; see~\eqref{equ:vol}.

\begin{thmabc}\label{thm:coincidence}
	Let $\quiv=\quiv(P)$ be a forest quiver with $m$ vertices. We have
	\begin{align*}
		\lim_{s\to 0}s^{-mn}\topplain{\quiv}{n}(s^{-1}) &= \dfrac{e\!\left(P^{(n)}\right)}{(mn)!} = \left(\dfrac{e(P)}{m!}\right)^n = \lim_{t\to 1}(1 - t)^{mn} \zcred{\quiv}{n}. 
	\end{align*}
\end{thmabc}

\subsection{Additional connections}\label{sec:connections}

We describe a few additional ways the forest $P$-Igusa functions fit within
the larger context of zeta functions coming from algebra. We refer the reader
to Section~1.3 of~\cite{LV/23}, describing in detail how representation zeta
functions of quivers arise as graded submodule zeta functions---both of which
are well studied~\cite{MV2,Rossmann/18a,Vantomme/23}. We briefly describe the
connection here. The path algebra of a quiver is naturally graded, and
enumerating finite-index subrepresentations of a representation is equivalent
to enumerating finite-index graded submodules of a corresponding path-algebra
module. In our context, the solvable and nilpotent path algebras yield the
same graded submodule zeta functions.

\subsubsection{Igusa functions}\label{subsubsec:Igusa}

The \define{Igusa function} of degree $n$ is defined as 
\begin{align*}
	\mathrm{I}_n(Y, T_1, \dots, T_n) &= \sum_{I\subseteq [n]} \binom{n}{I}_{Y} ~\prod_{i\in I} \dfrac{T_i}{1 - T_i},
\end{align*}
and it is an important generating function in lattice
enumeration~\cite{MV2, SV}.  We describe how
Theorem~\ref{thmabc:id-thick} generalizes the well-known formula
\begin{align}\label{eqn:ZF-o^n}
	\zeta_{\lri^{n}}(s) &= \prod_{i=0}^{n-1} \left(1 - q^{i-s}\right)^{-1} = \mathrm{I}_n\left(q^{-1}, \left(q^{i(n-i) -is}\right)_{i\in [n]}\right),
\end{align}
enumerating the finite-index sublattices of $\lri^n$; see, for instance,
\cite[Ex.~2.20]{Voll/11}. Indeed, let $P$ be the poset with one
element. Hence, $L(P,n)$ is in bijection with $[n]$, and $\Delta(L(P,n))$ is in
bijection with the set of subsets~$I\subseteq [n]$.  Furthermore, it is a
simple consequence of~\eqref{eqn:Gamma} that for all chains
$C = (v^{(1)}\trianglelefteq \cdots \trianglelefteq
v^{(k)})\in\Delta(L(P,n))$,
\begin{align*}
	\Phi_C(Y) &= \Gamma_{\quiv(P,C), n, d(P,C)}(Y) = \binom{n}{\{v^{(1)}, \dots, v^{(k)}\}}_Y ,
\end{align*}
where we abuse notation by identifying the unique entry of $v^{(i)}$ with
$v^{(i)}$. Therefore, 
\begin{align*}
	\PI{P}{n} &= \mathrm{I}_n\left(Y, (T_i)_{i\in[n]}\right) . 
\end{align*}

\subsubsection{Generalized Igusa functions and weak order zeta functions}\label{subsubsec:GIgusa}

Although we do not need such generality here, the forest
$P$-Igusa function can be generalized further to cover the so-called
generalized Igusa functions~\cite[Def.~3.5]{CSV/24}. This is done by
generalizing two aspects.

A graphical forest poset $P$ is the disjoint union of directed trees $P_1,\dots,
P_c$, so $L_0(P,n)=\prod_{i=1}^cL_0(P_i,n)$, where
$L_0(P,n)=L(P,n)\cup\{(0,\dots, 0)\}$. The first generalization is to drop the
assumption that each component has the same $n$ and work instead with
$L(P,\bm{n}) := \left( \prod_{i=1}^cL_0(P_i,n_i)
\right)\setminus\{(0,\dots,0)\}$ for a composition $\bm{n}=(n_1,\dots,
n_c)\in\N^c$. The second generalization is similar. Let $\bm{Y}=(Y_1,\dots,
Y_c)$ be variables. Each $C\in \Delta(L(P,\bm{n}))$ induces a multichain $C_i$
of $L_0(P_i, n_i)$; take $\Phi_C(\bm{Y})=\prod_{i=1}^c\Phi_{C_i}(Y_i)$. The fact
that $C_i$ might be a proper multichain does not have any impact on the
polynomial $\Phi_{C_i}$.

With these, the generalized Igusa functions, denoted by
$\mathrm{I}_{\bm{n}}^{\mathrm{WO}}(\bm{Y};\bm{T})$, arise from the corresponding
forest $P$-Igusa functions whenever $P$ is an antichain. In particular, for
$n_1=\cdots = n_c = n\in\N$,
\begin{align}\label{eqn:weak-orders}
	\mathrm{I}_{\bm{n}}^{\mathrm{WO}}((Y)_{i\in [c]};(T_v)_{v\in L(P,n)}) &= \Igusaplain{P}{n}(Y, (T_v)_{v\in L(P,n)}),
\end{align}
where $P$ is the antichain on $[c]$. Additionally~\eqref{eqn:weak-orders}
recovers the weak order zeta function (cf.~\cite[Def.~2.9]{SV1/15}) by setting
$Y=0$. See also~\cite[Ex.~3.6]{CSV/24}.

\subsection{Organization of the paper}

In Section~\ref{sec:not} we collect some notation used throughout the paper. In
Section~\ref{sec:id-thick} we lay the ground for the proofs of our main theorems
by gathering a few results about id-thick representations of Hasse quivers.
Section~\ref{sec:zeta} is where we prove our main results about local,
topological, and reduced representation zeta functions associated with
id-thick-representations of forest quivers. In Section~\ref{sec:conjectures} we
present conjectures regarding both the local and topological zeta functions. We
close with Section~\ref{sec:examples} with a number of examples and a recursive
formula for the forest $P$-Igusa functions defined in
Definition~\ref{def:P-Igusa}.

\section{Notation}\label{sec:not}

Throughout we write $\N=\{1,2,\dots,\}$ and $\N_0 = \N \cup \{0\}$. Given sets
$A$ and $B$, we write $B^A$ for the set of functions from $A$ to~$B$.  Given
$f\in B^A$ and $a\in A$, we often write $f_a$ instead of~$f(a)$.

\subsection{Multinomial coefficients}

For $n\in \N$, $k\in [n]_0$, and a variable $X$, the $X$-binomial coefficient is
\begin{align*}
	\binom{n}{k}_X &= \prod_{i=1}^k \dfrac{1 - X^{n - i + 1}}{1 - X^i} \in \Z[X] .
\end{align*}
For $I\subseteq [n]$ with $I = \{i_1,\dots, i_k\}$ and $i_1<\cdots <i_k\leq
i_{k+1}=n$, the $X$-multinomial coefficient is
\begin{align*}
	\binom{n}{I}_X &= \prod_{j=1}^{k} \binom{i_{j+1}}{i_{j}}_X \in \Z[X] .
\end{align*}

\subsection{Quivers}\label{sec:quiver-notation}

A quiver $\quiv$ is a directed graph, formally a quadruple
$(Q_{0},Q_{1},\head,\tail)$, where $Q_{0}$ and $Q_{1}$ are finite sets, called
the set of vertices and arrows of $\quiv$, respectively, and
$\head,\tail:Q_{1}\rightarrow Q_{0}$ are maps assigning to each arrow its head
(codomain) and tail (domain), respectively.  We often abbreviate representations
$\left(\Lambda_{i},\Lambda_{\alpha}\right)_{i\in Q_{0},\alpha\in Q_{1}}$ to
$\left(\Lambda_{i},\Lambda_{\alpha}\right)$ when the quiver $\quiv$ is clear. If
$\Lambda'$ is a subrepresentation of $\Lambda$, we denote this by $\Lambda' \leq
\Lambda$.  

\subsection{Partitions}

For us a partition $\lambda=(\lambda_i)_{i\in \N}$ is a monotone sequence of
non-negative integers that converges to $0$, whose parts are the
positive entries. Let $\mathcal{P}_n$ be the set of partitions with at most $n$
parts. Write $|\lambda|=\sum_i\lambda_i$. Let $m_i(\lambda)$ be the number of
parts of $\lambda$ equal to $i$. The conjugate partition $\lambda'$ of $\lambda$
is given by $\lambda_i' = \# \{j\in \N ~|~ \lambda_j\geq i\}$ for all $i\in \N$.
For partitions $\lambda,\mu\in \mathcal{P}_n$, write $\mu\subseteq \lambda$ if
$\mu_i\leq \lambda_i$ for all $i\in \N$, which defines a partial order on
$\mathcal{P}_n$. 

\subsection{Posets}\label{sec:posets}

Throughout, $P$ denotes a poset on $m$ elements. A homomorphism $\phi : P\to P'$
of posets is an order-reversing function. A multichain of $P$ is a finite
totally ordered multi-subset of $P$, in other words, a chain with finite
repetitions. And the (infinite) set of finite multichains of $P$ is denoted by
$\multichains(P)$.

\subsection{Local rings} Throughout, $\lri$ denotes a compact discrete valuation ring (cDVR) of arbitrary characteristic, with unique maximal ideal $\mfp$ and residue field cardinality $q= |\lri/\mfp|$, a prime power. 

\section{Id-thick representations and quiver Grassmannians}\label{sec:id-thick}

We look at a two different classes of quiver Grassmannians associated
with id-thick representations of quivers: forests and products of
forests by chains.  The former are shown, in
Section~\ref{subsec:rigid-id-thick}, to be rigid and, hence, have
smooth defining $\Z$-schemes. The latter are shown to be
non-rigid yet have smooth defining $\Z$-schemes in
Section~\ref{sec:smooth}.

\subsection{Rigid id-thick representations}\label{subsec:rigid-id-thick}

Let $\quiv$ be a quiver, $R$ an arbitrary commutative ring, and $\mathrm{Rep}_R(\quiv)$ be the
category whose objects are $R$-representations of $\quiv$ and whose morphisms
are the $R$-linear homomorphisms between representations. An object $\Lambda$ in
this category is \define{rigid} if $\mathrm{Ext}_{\quiv}^1(\Lambda,\Lambda)$ is
trivial; see~\cite[Sec.~2.1.3]{IEFR/21} and~\cite{C-B/24}. Fix $n\in\N$ and
recall from Section~\ref{subsubsec:rep.from.pos} the notion of $R^n$-id-thick
representation of~$\quiv$ for an $n\in\N$.

\begin{lem}\label{lem:rigid}
	Assume $\quiv$ is acyclic with at most one arrow between
	vertices. Let $\Lambda$ be the $\Z^n$-id-thick representation of
	$\quiv$. Then $\Lambda$ is rigid if and only if $\quiv$ is a forest.
\end{lem}

\begin{proof}
	We prove this for $\quiv$ connected. Using
	\cite[Sec.~2.1.2]{IEFR/21}, the cokernel of
	\begin{align*}
		\Phi_{\Lambda} &: \bigoplus_{i\in Q_0} \End(\Lambda_i) \longrightarrow \bigoplus_{\alpha\in Q_1} \Hom(\Lambda_{\tail(\alpha)}, \Lambda_{\head(\alpha)}), & (f_i)_i &\longmapsto (f_{\tail(\alpha)} - f_{\head(\alpha)})_{\alpha}
	\end{align*}
	is isomorphic to $\mathrm{Ext}_{\quiv}^1(\Lambda,\Lambda)$ since
	$\Lambda_i\cong \Z^n$ for all $i\in Q_0$. It follows that $\Phi_{\Lambda}$
	is equivalent to $\varphi\otimes \id : \Z^{Q_0}\otimes\Z^{n^2}\to
	\Z^{Q_1}\otimes\Z^{n^2}$, where $\varphi: \Z^{Q_0}\to \Z^{Q_1}$ is given by
	the incidence matrix of the underlying directed graph of $\quiv$. Hence, the
	cokernel of $\Phi_{\Lambda}$ is trivial if and only if the cokernel of
	$\varphi$ is trivial. The latter holds if and only if $\quiv$ is a tree.
\end{proof}

Let $\Lambda$ be a $\Z$-representation of $\quiv$ and $d = (d_i)\in \N_0^{Q_0}$.
The \define{quiver Grassmannian} $\Gr_d(\Lambda)$ is a projective scheme over
$\Z$ whose $K$-points parametrizes the $K$-subrepresentations $\Lambda'$ of
$\Lambda$ such that $\dim_K(\Lambda_i') = d_i$ for all $i\in Q_0$. The following
proposition is a specialization of results from~\cite{IEFR/21}.

\begin{prop}\label{prop:rigid}
  Assume $\quiv$ is a forest quiver. Let $\Lambda$ be the $\Z^n$-id-thick
  representation of $\quiv$. For all $d\in\N_0^{Q_0}$, the $\Z$-scheme
  $\mathcal{X}$ defined by $\Gr_d(\Lambda)$ is projective and smooth of relative
  dimension $\langle d, n-d\rangle_{\quiv}$. Moreover, there exists a polynomial
  $\varphi\in\Z[X]$ with non-negative coefficients such that for all prime
  powers $q$, the number of $\mathbb{F}_q$-points of $\mathcal{X}$ is
  $\varphi(q)$.
\end{prop}

\begin{proof}
	This follows from \cite[Cor.~2, Lem.~45]{IEFR/21} and the discussion in
	\cite[Sec.~4.1]{IEFR/21}.
\end{proof}

In fact, the polynomial $\varphi(X)\in \Z[X]$ in Proposition~\ref{prop:rigid} is
a product of $X$-binomial coefficients. This is easily deduced from
Proposition~\ref{prop:smooth-example}.

\subsection{Smooth non-rigid id-thick representations}\label{sec:smooth}

We consider a class of quivers whose id-thick representations are
generally not rigid. These are quivers given by a product of a forest
with a path. The product $\quiv\times \quiv'$ of quivers $\quiv$ and
$\quiv'$ has vertices $Q_0\times Q_0'$ and arrows (in bijection with)
$Q_1\times Q_0' \cup Q_0\times Q_1'$. By Lemma~\ref{lem:rigid}, the
id-thick representations of these quivers are rigid only under special
conditions. 

Let $\mathsf{F}=(F_0,F_1,\head,\tail)$ be a forest quiver. For $v\in F_0$, we set $N_0(v)=\{v\}$, and for $k\in \N$, we define
\begin{equation}\label{eqn:N_pm}
	\begin{split}
		N_k^+(v)
		&= \left\{
		u\in F_0\setminus\bigcup_{j=0}^{k-1}N_j(v)
		\ \middle|\
		\exists w\in N_{k-1}(v),\ (w\rightarrow u)\in F_1
		\right\},\\
		N_k^-(v)
		&= \left\{
		u\in F_0\setminus\bigcup_{j=0}^{k-1}N_j(v)
		\ \middle|\
		\exists w\in N_{k-1}(v),\ (w\leftarrow u)\in F_1
		\right\},\\
		N_k(v) &= N_k^-(v)\cup N_k^+(v).
	\end{split}
\end{equation}
Thus $N_k(v)$ consists of the vertices at distance $k$ from $v$ in the
underlying undirected forest. Because $F$ is a forest, each $u\in N_k(v)$, with
$k\geq 1$, has a unique neighbor $w\in N_{k-1}(v)$. We denote this vertex by
$n_v(u)$. Let
\begin{align*}
	N^+(v) &= \bigcup_{k\geq 1}N_k^+(v), & N^-(v) &= \bigcup_{k\geq 1}N_k^-(v).
\end{align*}
Note that $\{v\}\cup N^+ \cup N^-\subseteq F_0$ comprises one component of
$\mathsf{F}$.

A set $D\subseteq F_0$ is a \define{distinguished set of $\mathsf{F}$}
if $D$ contains exactly one vertex for each component of $\mathsf{F}$;
its elements are called \define{distinguished vertices}. Write
\begin{align*}
	N^+(D)&=\bigcup_{u\in D}N^+(u), & N^-(D)&=\bigcup_{u\in
		D}N^-(u),
\end{align*}
and $\neigh{D}{u} = \neigh{v}{u}$ whenever $u$ is in the
same component as the distinguished vertex $v\in D$.

For $m\in \N$, we denote by $\mathsf{P}_m$ the (``path'') quiver with
vertices $[m]$ and arrows $i+1 \to i$ for $i\in [m-1]$. Fix a forest
quiver $\mathsf{F}=(F_0, F_1, \tail_F, \head_F)$ and define,
setting $d_{F_0\times \{0\}} = n$ and $d_{F_0\times \{m+1\}} = 0$,
\begin{align*}
	\mathsf{In}(X) &= \prod_{v\in N^-(D)}~\prod_{i=1}^m\binom{d_{(n_D(v), i)} - d_{(v,i+1)}}{d_{(v,i)} - d_{(v, i+1)}}_X, \\ 
	\mathsf{Out}(X) &= \prod_{w\in N^+(D)}~\prod_{i=1}^m \binom{d_{(w,i-1)} - d_{(n_D(w),i)}}{d_{(w,i)} - d_{(n_D(w),i)}}_X.
\end{align*}
and
\begin{align}\label{eqn:Gamma}
	\Gamma_{\quiv,n,d,D}(X) &= \mathsf{In}(X) \mathsf{Out}(X) \prod_{u\in D}\binom{n}{\{d_{(u,1)}, d_{(u,2)}, \dots, d_{(u,m)}\}}_X  \in\Z[X].
\end{align}

Let $m\in\N$ and write $\quiv = \mathsf{F}\times \mathsf{P}_m =
(Q_0,Q_1,\tail,\head)$. We define a new quiver $\widehat{\quiv} =
(Q_0,\widehat{Q}_1,\widehat{\tail},\widehat{\head})$ from $\quiv$ by including
additional arrows:
\begin{align*}
	\widehat{Q}_1 &= Q_1 \cup \left\{(\tail_F(\alpha), i+1) \to (\head_F(\alpha),i) ~\middle|~ \alpha\in F_1,\ i\in [m-1]\right\} .
\end{align*}
Figure~\ref{fig:extended} shows an example of $\widehat{\quiv}$ for
$\mathsf{F}$ given by $\bullet\to\bullet\to\bullet$ and $m=2$ with
arrows from $\widehat{Q}_1\setminus Q_1$ in blue. The following lemma
relates the degree of the polynomial $\Gamma_{\quiv,n,d,D}(X)$ (and
thus the relative dimension of the $\Z$-scheme
$\mathcal{X}_{\quiv,n,d,D}$ featuring in
Proposition~\ref{prop:smooth-example}) to the Euler--Ringel form of
$\widehat{\quiv}$; cf.~\eqref{equ:euler-ringel}.

\begin{figure}[h]
	\centering
	\begin{tikzpicture}
		\node[circle, fill=black, inner sep=1.75pt, outer sep=2pt] (a1) at (-1.5,0) {};
		\node[circle, fill=black, inner sep=1.75pt, outer sep=2pt] (b1) at (0,0) {};
		\node[circle, fill=black, inner sep=1.75pt, outer sep=2pt] (c1) at (1.5,0) {};
		\node[circle, fill=black, inner sep=1.75pt, outer sep=2pt] (a2) at (-1.5,1.25) {};
		\node[circle, fill=black, inner sep=1.75pt, outer sep=2pt] (b2) at (0,1.25) {};
		\node[circle, fill=black, inner sep=1.75pt, outer sep=2pt] (c2) at (1.5,1.25) {};
		\draw[-stealth, line width=1pt] (a2) -- (a1);
		\draw[-stealth, line width=1pt] (b2) -- (b1);
		\draw[-stealth, line width=1pt] (c2) -- (c1);
		\draw[-stealth, line width=1pt] (a1) -- (b1);
		\draw[-stealth, line width=1pt] (b1) -- (c1);
		\draw[-stealth, line width=1pt] (a2) -- (b2);
		\draw[-stealth, line width=1pt] (b2) -- (c2);
		\draw[-stealth, line width=1pt, blue] (a2) -- (b1);
		\draw[-stealth, line width=1pt, blue] (b2) -- (c1);
	\end{tikzpicture}
	\caption{An example of a $\widehat{\quiv}$}
	\label{fig:extended}
\end{figure}

\begin{lem}\label{lem:deg}
	Assume $\quiv= \mathsf{F}\times \mathsf{P}_m$ for some forest quiver
	$\mathsf{F}$ and $m,n\in\N$. Let $D$ be a distinguished set for $\mathsf{F}$. For $d\in [n]_0^{Q_0}$, with $d_{\tail(\alpha)}\leq d_{\head(\alpha)}$
	for each $\alpha\in Q_1$, 
	\begin{align*}
		\deg \Gamma_{\quiv,n,d,D}(X) &= 2\langle d, n-d \rangle_{\quiv} - \langle d, n-d \rangle_{\widehat{\quiv}} .
	\end{align*}
\end{lem}

\begin{proof}
	It suffices to prove the lemma when $\mathsf{F}$ is a tree. Let $D=\{u\}$.
	From~\eqref{eqn:Gamma}, the degree of $\Gamma_{\quiv,n,d}$ is $\delta^{\circ}
	+ \delta^+ + \delta^-$, where 
	\begin{align*}
		\delta^{\circ} &= \sum_{i\in [m]} d_{(u,i)}(d_{(u, i-1)} - d_{(u,i)}) = \sum_{i\in [m]}\left(d_{(u,i)}(n - d_{(u,i)}) - d_{(u,i)}(n - d_{(u, i-1)})\right), \\
		\delta^- &= \sum_{v\in N^-(u)}\sum_{i\in [m]} (d_{(v,i)} - d_{(v, i+1)})(d_{(n_u(v), i)} - d_{(v,i)}) , \\
		\delta^+ &= \sum_{v\in N^+(u)}\sum_{i\in [m]} (d_{(v,i)} - d_{(n_u(v),i)})(d_{(v,i-1)} - d_{(v,i)}). 
	\end{align*}
	For $v\in N^-(u)$ and $i\in [m]$, write $x=(v,i)$, $y=(n_u(v), i)$, and
	$z=(v,i+1)$. Thus, $x\to y$ and $z\to x$ are in $Q_1$, and $z\to y$ is
	contained in $\widehat{Q}_1\setminus Q_1$. The $(v,i)$-summand of $\delta^-$
	is equal to
	\begin{align*}
		d_{x}(n - d_{x}) - d_{x}(n - d_{y}) - d_{z}(n - d_{x}) + d_{z}(n - d_{y}).
	\end{align*}
	A similar rearrangement of $\delta^+$ proves the lemma.
\end{proof}

To prove smoothness of the quiver Grassmannians associated with the
$\Z^n$-id-thick representation of $\mathsf{F}\times \mathsf{P}_m$,
where $\mathsf{F}$ is a forest, we show that the defining $\Z$-scheme
is an iterated relative Grassmann bundle.  

\begin{prop}\label{prop:smooth-example} 
	Let $\mathsf{F}$ be a forest quiver with distinguished set $D$ and $\quiv =
	\mathsf{F}\times \mathsf{P}_m$ for $m\in \N$. Let $\Lambda$ be the
	$\Z^n$-id-thick representation of $\quiv$. For  all $d\in [n]_0^{Q_0}$ with $d_{\tail(\alpha)}\leq d_{\head(\alpha)}$
	for each $\alpha\in Q_1$, the
	scheme $\mathcal{X}_{\quiv,n,d}$ over $\Z$ defining $\mathrm{Gr}_d(\Lambda)$
	is projective, smooth of relative dimension 
	\[ 
	2\langle d, n-d\rangle_{\quiv} - \langle d,n-d\rangle_{\widehat{\quiv}}, 
	\]
	over $\Spec\Z$ and, for all prime powers~$q$,
	\begin{align*}
		\# \mathcal{X}_{\quiv,n,d}(\mathbb{F}_q) = \Gamma_{\quiv,n,d,D}(q) . 
	\end{align*}
\end{prop}

\begin{remark}[Key idea in the proof of Proposition~\ref{prop:smooth-example}]\label{rem:key}
	We summarize the key idea of the proof here with $\Lambda$ the
	$K^n$-id-thick representation of $\quiv$ for $\mathsf{F}$ a
	tree and $K$ a \emph{field}.  Choose a vertex $u$ of $\mathsf{F}$,
	and construct a flag of subspaces $U_{(u,m)}\leq U_{(u,m-1)}\leq
	\cdots \leq U_{(u,1)}$ of $K^n$ for the vertices $(u,i)$
	with such that $\dim U_{(u,i)}=d_{(u,i)}$ for all $i\in [m]$. Assume
	$v\in N_1^-(u)$ and $w\in N_1^+(u)$. For $v$, start by choosing a
	subspace $U_{(v,m)}\leq U_{(u,m)}$ with $\dim
	U_{(v,m)}=d_{(v,m)}$. Then choose a subspace $U_{(v,i)}$ such that
	$U_{(v,i+1)} \leq U_{(v,i)} \leq U_{(u,i)}$ with $\dim U_{(v,i)} =
	d_{(v,i)}$ for $i\in [m-1]$. For $w$, choose similarly except
	starting with $(w,1)$ and ending with $(w,m)$. After a subspace for
	each vertex in $N_1(u)$ is chosen, consider $N_2(u)$, $N_3(u)$, and
	so on with the same case distinction as above.
\end{remark}

\begin{proof}[Proof of Proposition~\ref{prop:smooth-example}]
	It suffices to prove the statement for $\mathsf{F}$ a tree with
	distinguished vertex $u\in F_0$. We prove smoothness over $\Z$ by
	constructing a tower
	\begin{align}\label{eqn:smooth-tower}
		\Spec(\Z) &\leftarrow \mathcal{X}^{(0)} \leftarrow \mathcal{X}^{(1)} \leftarrow \cdots \leftarrow \mathcal{X}^{(r)} ,
	\end{align}
	where each morphism is a fiber product of relative Grassmannians. For a
	locally free sheaf $\mathcal{E}$ of rank $n$, the relative Grassmannian
	$\mathcal{G}r(k, \mathcal{E})$ parametrizes the rank-$k$ subbundles of
	$\mathcal{E}$; note that this is dual to, say,~\cite[Sec.~16.4]{Vakil/25}.
	
	Let $\mathcal{X}_0=\Spec\Z$, let $\mathcal{V}$ be the trivial rank-$n$
	vector bundle on $\mathcal{X}_0$, and set
	\begin{align*}
		\mathcal{U}_{u,0} &= \mathcal{V}, & d_{(u,0)} &= n.
	\end{align*}
	For each $i\in[m]$, recursively define
	\begin{align}\label{eqn:initial_X_i}
		\mathcal{X}_i &= \mathcal{G}r\left(d_{(u,i)}, \mathcal{U}_{u,i-1}\right)_{\mathcal{X}_{i-1}},
	\end{align}
	with $\pi_i:\mathcal{X}_i\to\mathcal{X}_{i-1}$ the structure morphism. There
	is a universal short exact sequence (see, for
	example,~\cite[Sec.~16.4.1]{Vakil/25})
	\begin{equation}\label{eqn:initial-ses}
		0\longrightarrow \mathcal{U}_{u,i} \longrightarrow \pi_i^*\mathcal{U}_{u,i-1} \longrightarrow \mathcal{Q}_{u,i} \longrightarrow 0,
	\end{equation}
	where $\mathcal{U}_{u,i}$ is the tautological subbundle of rank $d_{(u,i)}$
	and $\mathcal{Q}_{u,i}$ is the tautological quotient bundle of rank
	$d_{(u,i-1)}-d_{(u,i)}$. Hence, $\pi_i$ is smooth and projective of relative
	dimension $d_{(u,i)}(d_{(u,i-1)}-d_{(u,i)})$. It follows that
	$\pi_1\circ\cdots\circ\pi_m: \mathcal{X}_m\rightarrow\Spec\Z$ is smooth and
	projective of relative dimension
	\begin{align*}
		\sum_{i=1}^m d_{(u,i)}(d_{(u,i-1)}-d_{(u,i)}) &= \deg \binom{n}{\{d_{(u,1)},d_{(u,2)},\dots,d_{(u,m)}\}}_X.
	\end{align*}
	
	On $\mathcal{X}_m$ there is a canonical descending flag of subbundles of
	$\mathcal{V}_{\mathcal{X}_m} = \mathcal{V} \otimes_{\Z}
	\mathcal{O}_{\mathcal{X}_m}$. For each $i\in[m]$, let
	$p_i=\pi_{i+1}\circ\cdots\circ\pi_m: \mathcal{X}_m \to \mathcal{X}_i$, where
	$p_m$ is the identity, and for each $i\in [m]$, define the subbundle
	\begin{align*}
		\mathcal{W}_{u,i}=p_i^*\mathcal{U}_{u,i} \subseteq \mathcal{V}_{\mathcal{X}_m},
	\end{align*}
	which has rank~$d_{(u,i)}$. Moreover, the inclusion
        $\mathcal{U}_{u,i+1} \subseteq \pi_{i+1}^*\mathcal{U}_{u,i}$
        from~\eqref{eqn:initial-ses} implies
        $\mathcal{W}_{u,i+1}\subseteq\mathcal{W}_{u,i}$ by pulling back along
        $p_{i+1}:\mathcal{X}_m\to\mathcal{X}_{i+1}$, where we use the fact
        that $p_i^*\mathcal{U}_{u,i} =
        p_{i+1}^*\pi_{i+1}^*\mathcal{U}_{u,i}$. Hence,
	\begin{align}\label{eqn:initial_flag}
		\mathcal{W}_{u,m} &\subseteq \mathcal{W}_{u,m-1} \subseteq \cdots \subseteq \mathcal{W}_{u,1} \subseteq \mathcal{V}_{\mathcal{X}_m}.
	\end{align}
	
	We continue constructing a tower of smooth morphisms of schemes by
	moving away from $u$ in $\mathsf{F}$. For $k\in\N_0$, let
	$B_k(u)=\bigcup_{i=0}^k N_i(u)$ and $r\in\N_0$ be the smallest
	integer such that $N_{r+1}(u)=\varnothing$.  Set $\mathcal{X}^{(0)}
	= \mathcal{X}_m$ from~\eqref{eqn:initial_X_i}; we construct the
	tower in~\eqref{eqn:smooth-tower} by recursively defining
	$\Z$-schemes equipped with universal subbundles as follows. For each
	$k\in[r]_0$, attached to $\mathcal{X}^{(k)}$ are subbundles
	$\mathcal{W}_{x,i}\subseteq \mathcal{V}_{\mathcal{X}^{(k)}}$ for all
	$x\in B_k(u)$ and $i\in [m]$ such that
	\begin{enumerate}[label=$(\alph*)$, ref=$(\alph*)$]
		\item for each $x\in B_k(u)$, the subbundles form a flag
		$\mathcal{W}_{x,m}\subseteq \cdots \subseteq \mathcal{W}_{x,1}$ in
		$\mathcal{V}_{\mathcal{X}^{(k)}}$ with $\mathrm{rank}(\mathcal{W}_{x,i})
		= d_{(x,i)}$ for all $i\in[m]$; \label{property1}
		\item for each arrow $x\to y$ of $\mathsf{F}$ with $x,y\in B_k(u)$ and each
		$i\in[m]$, we have an inclusion of subbundles $\mathcal{W}_{x,i}\subseteq
		\mathcal{W}_{y,i}$ in $\mathcal{V}_{\mathcal{X}^{(k)}}$. \label{property2}
	\end{enumerate}
	
	We have established~\ref{property1} for $\mathcal{X}^{(0)}$
	in~\eqref{eqn:initial_flag}, and~\ref{property2} is vacuous for
	$\mathcal{X}^{(0)}$. For $k\in[r]$, assume $\mathcal{X}^{(k-1)}$ has been
	constructed, that it is smooth and projective over $\Z$, and that it carries
	subbundles $\mathcal{W}_{x,i}\subseteq \mathcal{V}_{\mathcal{X}^{(k-1)}}$
	for all $x \in B_{k-1}(u)$ and $i \in [m]$ satisfying~\ref{property1}
	and~\ref{property2}. We construct $\mathcal{X}^{(k-1)}$-schemes for each of
	the vertices $v\in N_k(u)$. Set $w=n_u(v)$, the unique neighbor of $v$ in
	$B_{k-1}(u)$. We have two cases based on the orientation of the edge between
	$v$ and $w$. 
	
	\underline{Case 1}: $v\to w$ (so $v\in N_k^-(u)$). We start at the top with
	$i=m+1$ and inductively go to $i-1$. Set $\mathcal{X}_{v,m+1} =
	\mathcal{X}^{(k-1)}$ and $\mathcal{U}_{v,m+1}=0$, and let
	$p_{v,m+1}:\mathcal{X}_{v,m+1} \to \mathcal{X}^{(k-1)}$ be the identity. Fix
	$i\in[m]$, and assume inductively that $\mathcal{X}_{v,i+1}$ has been
	constructed together with a morphism $p_{v,i+1}:\mathcal{X}_{v,i+1} \to
	\mathcal{X}^{(k-1)}$ and a universal subbundle $\mathcal{U}_{v,i+1}$ of rank
	$d_{(v,i+1)}$ such that
	\[
		\mathcal{U}_{v,i+1} \subseteq p_{v,i+1}^*\mathcal{W}_{w,i+1} \subseteq \mathcal{V}_{\mathcal{X}_{v,i+1}}.
	\]
	Since $\mathcal{W}_{w,i+1}\subseteq\mathcal{W}_{w,i}$, pulling back along
	$p_{v,i+1}$ gives $\mathcal{U}_{v,i+1} \subseteq
	p_{v,i+1}^*\mathcal{W}_{w,i}$. Hence, the quotient $\mathcal{E}_{v,i} =
	p_{v,i+1}^*\mathcal{W}_{w,i} / \mathcal{U}_{v,i+1}$ is locally free of rank
	$d_{(w,i)}-d_{(v,i+1)}$.
	
	Define
	\[
		\mathcal{X}_{v,i} = \mathcal{G}r\left( d_{(v,i)}-d_{(v,i+1)},\mathcal{E}_{v,i} \right)_{\mathcal{X}_{v,i+1}},
	\]
	with morphism $\pi_{v,i}:\mathcal{X}_{v,i} \to \mathcal{X}_{v,i+1}$, and
	$p_{v,i} = p_{v,i+1}\circ\pi_{v,i}: \mathcal{X}_{v,i} \to
	\mathcal{X}^{(k-1)}$. The associated universal short exact sequence is
	\[
		0\longrightarrow \mathcal{S}_{v,i} \longrightarrow \pi_{v,i}^*\mathcal{E}_{v,i} \longrightarrow \mathcal{Q}_{v,i} \longrightarrow 0,
	\]
	where $\mathcal{S}_{v,i}$ is locally free of rank $d_{(v,i)}-d_{(v,i+1)}$
	and $\mathcal{Q}_{v,i}$ locally free of rank $(d_{(w,i)}-d_{(v,i+1)}) -
	(d_{(v,i)}-d_{(v,i+1)}) = d_{(w,i)}-d_{(v,i)}$. Using the surjections from
	above $p_{v,i+1}^*\mathcal{W}_{w,i} \to \mathcal{E}_{v,i}$ and
	$\pi_{v,i}^*\mathcal{E}_{v,i} \to \mathcal{Q}_{v,i}$, define 
	\[
		\mathcal{U}_{v,i} = \ker\left( \pi_{v,i}^*p_{v,i+1}^*\mathcal{W}_{w,i} \longrightarrow \pi_{v,i}^*\mathcal{E}_{v,i} \longrightarrow \mathcal{Q}_{v,i} \right) \subseteq \mathcal{V}_{\mathcal{X}_{v,i}} . 
	\]
	By construction, there is a short exact sequence
	\[
		0\longrightarrow \pi_{v,i}^*\mathcal{U}_{v,i+1} \longrightarrow \mathcal{U}_{v,i} \longrightarrow \mathcal{S}_{v,i} \longrightarrow 0.
	\]
	Therefore, $\pi_{v,i}^*\mathcal{U}_{v,i+1} \subseteq \mathcal{U}_{v,i}
	\subseteq \pi_{v,i}^*p_{v,i+1}^*\mathcal{W}_{w,i}$ and
	$\rk(\mathcal{U}_{v,i}) = d_{(v,i)}$.
	
	Set $\mathcal{X}_v = \mathcal{X}_{v,1}$ and $p_v = p_{v,1}:\mathcal{X}_v \to
	\mathcal{X}^{(k-1)}$. For each $i\in [m]$, let $\rho_i = \pi_{v,i-1} \circ
	\cdots\circ \pi_{v,1}: \mathcal{X}_v \to \mathcal{X}_{v,i}$, where $\rho_1$
	is the identity, and define $\mathcal{W}_{v,i}=\rho_i^*\mathcal{U}_{v,i}$.
	Thus, $p_v = p_{v,i}\circ\rho_i$, and the subbundles $\mathcal{W}_{v,i}$
	satisfy
	\[
		\mathcal{W}_{v,m} \subseteq\cdots\subseteq \mathcal{W}_{v,1} \subseteq\mathcal{V}_{\mathcal{X}_v},
	\]
	together with $\mathcal{W}_{v,i} \subseteq p_v^*\mathcal{W}_{w,i}$ and
	$\rk(\mathcal{W}_{v,i}) = d_{(v,i)}$ for every $i\in[m]$. Hence,
	\ref{property1} holds for $v$, and \ref{property2} holds for the arrow $v\to
	w$.
	
	Moreover, each morphism $\pi_{v,i}:\mathcal{X}_{v,i} \to
        \mathcal{X}_{v,i+1}$ is a relative Grassmannian; it is hence
        projective and smooth. Therefore,
        $p_v:\mathcal{X}_v\to\mathcal{X}^{(k-1)}$ is projective and smooth of
        relative dimension
	\[
		\sum_{i=1}^m \left(d_{(v,i)}-d_{(v,i+1)}\right) \left(d_{(w,i)}-d_{(v,i)}\right) = \deg\prod_{i=1}^m \binom{d_{(n_u(v),i)}-d_{(v,i+1)}}{d_{(v,i)}-d_{(v,i+1)}}_X.
	\]
	
	\underline{Case 2}: $w\to v$ (so $v\in N_k^+(u)$). This case is similar to
	the first case, but we instead start with $i=0$ and inductively go to $i+1$.
	Set $\mathcal{X}_{v,0}=\mathcal{X}^{(k-1)}$ and $\mathcal{U}_{v,0} =
	\mathcal{V}_{\mathcal{X}^{(k-1)}}$, and let $p_{v,0}:\mathcal{X}_{v,0} \to
	\mathcal{X}^{(k-1)}$ be the identity. Fix $i\in[m]$, and assume inductively
	that $\mathcal{X}_{v,i-1}$ has been constructed together with a morphism
	$p_{v,i-1}:\mathcal{X}_{v,i-1}\to \mathcal{X}^{(k-1)}$ and a universal
	subbundle $\mathcal{U}_{v,i-1}$ of rank $d_{(v,i-1)}$ such that
	\[
		p_{v,i-1}^*\mathcal{W}_{w,i-1} \subseteq \mathcal{U}_{v,i-1} \subseteq \mathcal{V}_{\mathcal{X}_{v,i-1}}.
	\]
	Since $\mathcal{W}_{w,i}\subseteq\mathcal{W}_{w,i-1}$, pulling back along
	$p_{v,i-1}$ gives $p_{v,i-1}^*\mathcal{W}_{w,i} \subseteq
	\mathcal{U}_{v,i-1}$. Hence, the quotient $\mathcal{E}_{v,i} =
	\mathcal{U}_{v,i-1}/ p_{v,i-1}^*\mathcal{W}_{w,i}$ is locally free of rank
	$d_{(v,i-1)}-d_{(w,i)}$.
	
	Define
	\[
		\mathcal{X}_{v,i} = \mathcal{G}r\left( d_{(v,i)}-d_{(w,i)},\mathcal{E}_{v,i} \right)_{\mathcal{X}_{v,i-1}},
	\]
	with morphism $\pi_{v,i}:\mathcal{X}_{v,i} \to \mathcal{X}_{v,i-1}$, and
	$p_{v,i} = p_{v,i-1} \circ \pi_{v,i}: \mathcal{X}_{v,i} \to
	\mathcal{X}^{(k-1)}$. The associated universal short exact sequence is
	\[
		0\longrightarrow \mathcal{S}_{v,i}\longrightarrow \pi_{v,i}^*\mathcal{E}_{v,i} \longrightarrow\mathcal{Q}_{v,i} \longrightarrow 0,
	\]
	where $\mathcal{S}_{v,i}$ is locally free of rank $d_{(v,i)}-d_{(w,i)}$ and
	$\mathcal{Q}_{v,i}$ is locally free of rank $(d_{(v,i-1)}-d_{(w,i)}) -
	(d_{(v,i)}-d_{(w,i)}) =d_{(v,i-1)}-d_{(v,i)}$. Using the surjections from
	above $\mathcal{U}_{v,i-1} \to \mathcal{E}_{v,i}$ and
	$\pi_{v,i}^*\mathcal{E}_{v,i}\to \mathcal{Q}_{v,i}$, define
	\[
		\mathcal{U}_{v,i} = \ker\left(\pi_{v,i}^*\mathcal{U}_{v,i-1} \longrightarrow\pi_{v,i}^*\mathcal{E}_{v,i} \longrightarrow \mathcal{Q}_{v,i} \right) \subseteq \mathcal{V}_{\mathcal{X}_{v,i}} . 
	\]
	By construction, there is a short exact sequence
	\[
		0\longrightarrow \pi_{v,i}^*p_{v,i-1}^*\mathcal{W}_{w,i} \longrightarrow \mathcal{U}_{v,i} \longrightarrow \mathcal{S}_{v,i} \longrightarrow 0.
	\]
	Therefore, $\pi_{v,i}^*p_{v,i-1}^*\mathcal{W}_{w,i}\subseteq
	\mathcal{U}_{v,i} \subseteq\pi_{v,i}^*\mathcal{U}_{v,i-1}$ and
	$\rk(\mathcal{U}_{v,i})= d_{(v,i)}$.
	
	Set $\mathcal{X}_v=\mathcal{X}_{v,m}$ and $p_v = p_{v,m}: \mathcal{X}_v \to
	\mathcal{X}^{(k-1)}$. For each $i\in[m]$, let $\rho_i = \pi_{v,i+1} \circ
	\cdots \circ \pi_{v,m}: \mathcal{X}_v\to \mathcal{X}_{v,i}$, where $\rho_m$
	is the identity, and define $\mathcal{W}_{v,i}=\rho_i^*\mathcal{U}_{v,i}$.
	Thus, $p_v = p_{v,i} \circ \rho_i$, and the subbundles $\mathcal{W}_{v,i}$
	satisfy
	\[
		\mathcal{W}_{v,m} \subseteq\cdots\subseteq \mathcal{W}_{v,1} \subseteq \mathcal{V}_{\mathcal{X}_v},
	\]
	together with $p_v^*\mathcal{W}_{w,i} \subseteq \mathcal{W}_{v,i}$ and
	$\rk(\mathcal{W}_{v,i})=d_{(v,i)}$ for every $i\in[m]$. Hence,
	\ref{property1} holds for $v$, and \ref{property2} holds for the arrow $w\to
	v$.
	
	Moreover, each morphism $\pi_{v,i}: \mathcal{X}_{v,i} \to
	\mathcal{X}_{v,i-1}$ is a relative Grassmannian, hence projective and
	smooth. Therefore, $p_v:\mathcal{X}_v\to\mathcal{X}^{(k-1)}$ is projective
	and smooth of relative dimension
	\[
		\sum_{i=1}^m \left(d_{(v,i)}-d_{(w,i)}\right) \left(d_{(v,i-1)}-d_{(v,i)}\right) 
		= \deg \prod_{i=1}^m \binom{d_{(v,i-1)}-d_{(n_u(v),i)}}{d_{(v,i)}-d_{(n_u(v),i)}}_X.
	\]
	
	Now that both cases are finished, we put everything together. Define the
	fiber product over $\mathcal{X}^{(k-1)}$
	\begin{align}\label{eqn:Xk-fiber-product}
		\mathcal{X}^{(k)} &= \prod_{v\in N_k(u)} {}_{\mathcal{X}^{(k-1)}} \mathcal{X}_v,
	\end{align}
	taken with respect to the $p_v:\mathcal{X}_v\to \mathcal{X}^{(k-1)}$ from
	above. Let $p^{(k)}:\mathcal{X}^{(k)}\to \mathcal{X}^{(k-1)}$ be the induced
	projection. Since each $p_v$ is projective and smooth, $p^{(k)}$ is
	projective and smooth. Since properties~\ref{property1} and~\ref{property2}
	holds for each $v\in N_k(u)$ and each edge between $v$ and $n_u(v)$, they
	hold for $\mathcal{X}^{(k)}$, as needed.
	
	Lastly, we count the number of $\mathbb{F}_q$-points. Since each map in the
	tower~\eqref{eqn:smooth-tower} is a relative Grassmannian and the
	constructions are compatible with base change, the $\mathbb{F}_q$-point
	count of $\mathcal{X} := \mathcal{X}^{(r)}$ is the product of the
	$\mathbb{F}_q$-point counts of the successive Grassmannian fibers. There are
	three kinds of contributions indexed by $u$, $N^-(u)$, and $N^+(u)$. For
	$u$, the number of such flags is given by
	\[
		\binom{n}{\{d_{(u,1)}, d_{(u,2)}, \dots, d_{(u,m)}\}}_q. 
	\] 
	For $N^-(u)$ and $N^+(u)$, their contributions are given by $\mathsf{In}(q)$
	and $\mathsf{Out}(q)$, respectively. Hence, $\#\mathcal{X}(\mathbb F_q) =
	\Gamma_{\quiv,n,d,D}(q)$, and by Lemma~\ref{lem:deg}, $\mathcal{X}$ has
	relative dimension $2\langle d,n-d\rangle_{\quiv}-\langle
	d,n-d\rangle_{\widehat{\quiv}}$.
\end{proof}

A consequence of the proof is that the polynomial $\Gamma_{\quiv,n,d,D}(X)$
defined in~\eqref{eqn:Gamma} is independent of the choice of $D$. Thus, we write
\begin{align}\label{eqn:no-distinguished}
	\Gamma_{\quiv,n,d}(X) &= \Gamma_{\quiv,n,d,D}(X),
\end{align}
for some distinguished set $D$ of $\mathsf{F}$.

\begin{remark}\label{rem:Euler-char}
	It is clear from Proposition~\ref{prop:smooth-example} that the topological
	Euler characteristic of $\mathcal{X} = \mathcal{X}_{\quiv, n, d}$ satisfies
	$\chi(\mathcal{X}(\C)) = \Gamma_{\quiv,n,d}(1)$. To see this, note that the
	topological Euler characteristic of $\mathcal{X}(\C)$ is equal to its
	compactly-support Euler characteristic since $\mathcal{X}$ is smooth and
	projective. Proposition~\ref{prop:smooth-example} shows that $\mathcal{X}$
	is strongly polynomial-count as in \cite[p.~617]{HRV/08}. Thus, by Katz's
	theorem~\cite[Thm.~6.1.2(3)]{HRV/08} and~\cite[Rem.~2.1.6]{HRV/08}, it
	follows that $\chi(\mathcal{X}(\C)) = \Gamma_{\quiv,n,d}(1)$. This value at
	$Y=1$ also has combinatorial meaning: $\Gamma_{\quiv, n, d}(1)$ is the
	number of ways to assign subsets of $[n]$ to the vertices of $\quiv$ with
	containment relations via the arrows of $\quiv$ and cardinalities prescribed
	by $d$.
\end{remark}

\begin{remark}
	Note that $\widehat{\quiv}=\quiv$ if and only if $m=1$ or $F_1=\varnothing$.
	In these cases, Proposition~\ref{prop:smooth-example} matches what Irelli,
	Esposito, Franzen, and Reineke prove in \cite[Lem.~45]{IEFR/21} as $\Lambda$
	is rigid by Lemma~\ref{lem:rigid}.
\end{remark}

\section{Zeta functions}\label{sec:zeta}

\subsection{Local}\label{subsec:local}
We fix an arbitrary finite poset $P$---eventually assumed to be graphical
forest---and $n\in\N$. We write $\mathcal{L}_{P}(\lri^n)$ for the set of
finite-index subrepresentations of the $\lri^n$-id-thick representation of
$\quiv(P)$. Concretely, an element $\Lambda=(\Lambda_x)_{x\in P}$ of
$\mathcal{L}_{P}(\lri^n)$ is a $P$-tuple of $\lri$-submodules $\Lambda_x\leq
\lri^n$ such that $\Lambda_x \leq \Lambda_y$ whenever $x\leq_P y$ in $P$.

To each $\Lambda = (\Lambda_x) \in\mathcal{L}_{P}(\lri^n)$, we attach a function
\begin{align*}
	\lambda^{\Lambda} &: P\longrightarrow \mathcal{P}_n, &  x &\longmapsto \lambda(\lri^n/\Lambda_x),
\end{align*}
where $\lambda(\lri^n/\Lambda_x)\in \mcP_n$ is the elementary divisor type of the finite $\lri$-module~$\lri^n/\Lambda_x$.
\begin{lem}
	For $\Lambda\in\mathcal{L}_P(\lri^n)$, the map $\lambda^{\Lambda}$ is a poset
	homomorphism.
\end{lem}

\begin{proof}
	Suppose $x,y\in P$ such that $x\leq y$. Since  $\Lambda_x\leq \Lambda_y$ as
	$\lri^n$-modules, we have $\lambda(\lri^n/\Lambda_x) \supseteq
	\lambda(\lri^n/\Lambda_y)$.
\end{proof}

For a poset homomorphism $\xi : P \to \mathcal{P}_n$, let
\begin{align*}
	\mathcal{L}_{\xi}(\lri^n) &= \{\Lambda\in\mathcal{L}_P(\lri^n) ~|~ \forall x\in P,\ \lambda^{\Lambda}(x) = \xi(x)\} ,
\end{align*} 
and set $f_{n,\xi}(\lri) = \#\mathcal{L}_{\xi}(\lri^n)$. With this
notation, the representation zeta function $\zf{\quiv}{n}{\lri}$ may
be rewritten as
\begin{equation}\label{eqn:first-reduc}
	\zf{\quiv}{n}{\lri} = \sum_{\xi \in \Hom(P,\mathcal{P}_n)} f_{n,\xi}(\lri) \prod_{x\in P} q^{-|\xi(x)|s_x}. 
\end{equation}

We write $\xi'$ for the conjugate homomorphism of a fixed poset
homomorphism $\xi: P \to \mathcal{P}_n$, defined via $\xi'(x) =
(\xi(x))'$ for~$x\in P$.  For $i\in \N$, let $\xi_i : P \to \N_0$ be
the homomorphism obtained from $\xi$ by extracting the $i$th term of
the partition. Let
\begin{align*}
	\max(\xi) = \max\{\xi_1(x) ~|~ \forall x\in P\} \in \N_0.
\end{align*}
\begin{defn}
	A homomorphism $\xi: P \to \mathcal{P}_n$ is
	\define{reduced} if
	\begin{align*}
		\{\xi_i(x) ~|~ x\in P,\ i\in \N\} = [\max(\xi)]_0.
	\end{align*}
\end{defn}
\noindent Thus, a homomorphism is reduced if each positive integer less than its
maximum occurs as a part of a partition in the image. Recall from
Section~\ref{sec:posets} that $\multichains(P)$ is the set of finite multichains
of $P$.

\begin{lem}\label{lem:bijection-reduced}
	There is a bijection $h_n : \multichains(L(P, n))\to \Hom(P, \mathcal{P}_n)$
	that restricts to a bijection from $\Delta(L(P,n))$ to the subset of reduced
	homomorphisms.
\end{lem}

\begin{proof}
	We associate the empty chain in $\Delta(L(P,n))$ with the constant map $P\to
	\mathcal{P}_0$. Suppose $C$ is a multichain of $L(P,n)$ with cardinality
	$\ell\in\N$, counted with multiplicity. Write the terms of $C$ as
	$v^{(1)}\trianglelefteq v^{(2)} \trianglelefteq \cdots \trianglelefteq
	v^{(\ell)}$. For each $i\in [\ell]$, write $v^{(i)}=(v^{(i)}_x)_{x\in P}$. For
	each $x\in P$, define 
	\begin{align}\label{eqn:lambda_M}
		\lambda_{C,x} &= \left(v^{(1)}_x, v^{(2)}_x, \dots, v^{(\ell)}_x\right) \in \mathcal{P}_{\ell}.
	\end{align}
	Let $\xi_C : P \to \mathcal{P}_n$ be given by $x\mapsto \lambda_{C, x}'$.
	If $x\leq_P y$, then $v_x^{(i)}\geq v_y^{(i)}$ for all $i\in [\ell]$, so
	$\lambda_{C,x}\supseteq \lambda_{C,y}$, which is equivalent to
	$\lambda_{C,x}'\supseteq \lambda_{C,y}'$. Hence, $\xi_C$ is a homomorphism.
	Thus,
	\begin{align}\label{eqn:phi-def}
		h_n &: \multichains(L(P, n))\longrightarrow \Hom(P, \mathcal{P}_n), & h_n &: C \longmapsto \xi_C = (x \longmapsto \lambda_{C,x}')
	\end{align}
	is a bijection since its inverse is given by
	\begin{align*}
		\xi &\longmapsto \{\!\{\, (\xi_i'(x))_{x\in P} ~|~ i\in [\max(\xi)]\, \}\!\},
	\end{align*}
	
	For the last part, suppose $\xi\in\Hom(P,\mathcal{P}_n)$ is not reduced
	with $k\in [\max(\xi)]$ not occurring as a part of any of the $\xi(x)$
	for $x\in P$. Without loss of generality, assume $k+1$ occurs as a part. Let
	$C=h_n^{-1}(\xi)$ with terms $v^{(1)}\trianglelefteq \cdots \trianglelefteq
	v^{(\max(\xi))}$. Thus, $v_x^{(i)} = \xi_{i}'(x)$ for all $x\in P$.
	Since $k$ does not occur as a part and $k+1$ does, $v_x^{(k)} = v_x^{(k+1)}$
	for all $x\in P$. Hence, $C$ is not a chain.
\end{proof}

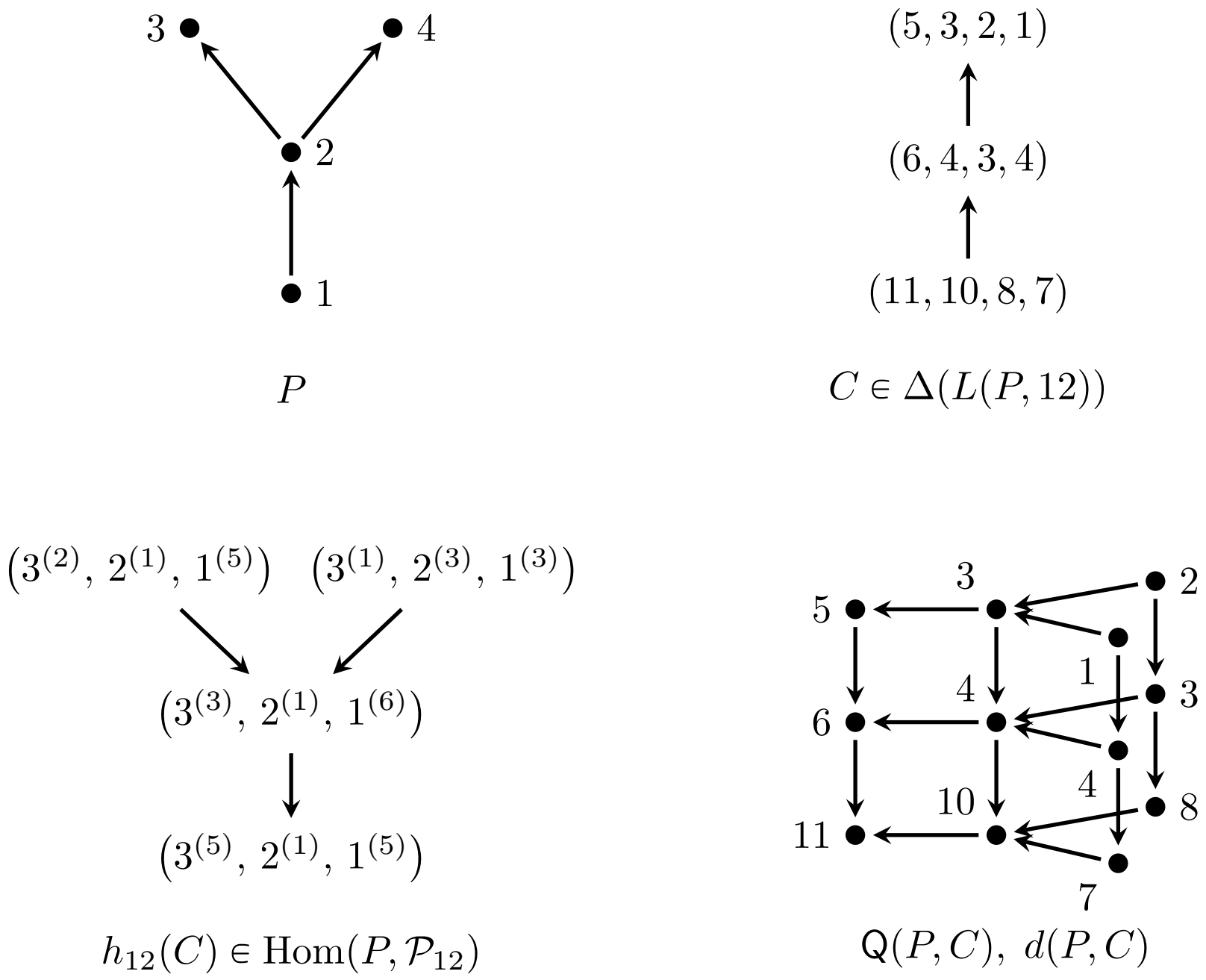
\begin{figure}[ht]
	\centering
	\begin{tikzpicture}
		
		
		\begin{scope}[shift={(0,4)}]
			\node[circle, fill=black, inner sep=1.75pt, outer sep=2pt] (p1) at (0,0) {};
			\node[circle, fill=black, inner sep=1.75pt, outer sep=2pt] (p2) at (0,1.25) {};
			\node[circle, fill=black, inner sep=1.75pt, outer sep=2pt] (p3) at (-0.9,2.35) {};
			\node[circle, fill=black, inner sep=1.75pt, outer sep=2pt] (p4) at (0.9,2.35) {};
			
			\draw[-stealth, line width=1pt] (p1) -- (p2);
			\draw[-stealth, line width=1pt] (p2) -- (p3);
			\draw[-stealth, line width=1pt] (p2) -- (p4);
			
			\node[right=-2pt of p1] {$1$};
			\node[right=-2pt of p2] {$2$};
			\node[left=-2pt of p3] {$3$};
			\node[right=-2pt of p4] {$4$};
			
			\node at (0,-0.85) {$P$};
		\end{scope}
		
		
		\begin{scope}[shift={(6, 4)}]
			\node[inner sep=1.75pt, outer sep=2pt] (c1) at (0,2.35) {$(5,3,2,1)$};
			\node[inner sep=1.75pt, outer sep=2pt] (c2) at (0,1.175) {$(6,4,3,4)$};
			\node[inner sep=1.75pt, outer sep=2pt] (c3) at (0,0) {$(11,10,8,7)$};
			
			\draw[-stealth, line width=1pt] (c2) -- (c1);
			\draw[-stealth, line width=1pt] (c3) -- (c2);
			
			\node at (0,-0.85) {$C\in\Delta(L(P,12))$};
		\end{scope}
		
		
		\begin{scope}[shift={(0,-1)}]
			\node[inner sep=1.75pt, outer sep=2pt] (a) at (-1.35,2.55)
			{$\left(3^{(2)},\,2^{(1)},\,1^{(5)}\right)$};
			
			\node[inner sep=1.75pt, outer sep=2pt] (b) at (1.35,2.55)
			{$\left(3^{(1)},\,2^{(3)},\,1^{(3)}\right)$};
			
			\node[inner sep=1.75pt, outer sep=2pt] (c) at (0,1.275)
			{$\left(3^{(3)},\,2^{(1)},\,1^{(6)}\right)$};
			
			\node[inner sep=1.75pt, outer sep=2pt] (d) at (0,0)
			{$\left(3^{(5)},\,2^{(1)},\,1^{(5)}\right)$};
			
			\draw[-stealth, line width=1pt] (a) -- (c);
			\draw[-stealth, line width=1pt] (b) -- (c);
			\draw[-stealth, line width=1pt] (c) -- (d);
			
			\node at (0,-0.85)
			{$h_{12}(C)\in\mathrm{Hom}(P,\mcP_{12})$};
		\end{scope}
		
		
		\begin{scope}[shift={(5,-0.8)}]
			\node[circle, fill=black, inner sep=1.75pt, outer sep=2pt] (q4)  at (0,2) {};
			\node[circle, fill=black, inner sep=1.75pt, outer sep=2pt] (q6)  at (0,1) {};
			\node[circle, fill=black, inner sep=1.75pt, outer sep=2pt] (q11) at (0,0) {};
			
			\node[circle, fill=black, inner sep=1.75pt, outer sep=2pt] (q3)  at (1.25,2) {};
			\node[circle, fill=black, inner sep=1.75pt, outer sep=2pt] (q4m) at (1.25,1) {};
			\node[circle, fill=black, inner sep=1.75pt, outer sep=2pt] (q10) at (1.25,0) {};
			
			\node[circle, fill=black, inner sep=1.75pt, outer sep=2pt] (q1)  at (2.33,1.75) {};
			\node[circle, fill=black, inner sep=1.75pt, outer sep=2pt] (q4r) at (2.33,0.75) {};
			\node[circle, fill=black, inner sep=1.75pt, outer sep=2pt] (q7)  at (2.33,-0.25) {};
			
			\node[circle, fill=black, inner sep=1.75pt, outer sep=2pt] (q2)  at (2.66,2.25) {};
			\node[circle, fill=black, inner sep=1.75pt, outer sep=2pt] (q3r) at (2.66,1.25) {};
			\node[circle, fill=black, inner sep=1.75pt, outer sep=2pt] (q8)  at (2.66,0.25) {};
			
			\draw[-stealth, line width=1pt] (q2) -- (q3);
			\draw[-stealth, line width=1pt] (q3) -- (q4);
			
			\draw[-stealth, line width=1pt] (q4) -- (q6);
			\draw[-stealth, line width=1pt] (q6) -- (q11);
			
			\draw[-stealth, line width=1pt] (q3) -- (q4m);
			\draw[-stealth, line width=1pt] (q4m) -- (q10);
			
			\draw[-stealth, line width=1pt] (q2) -- (q3r);
			\draw[-stealth, line width=1pt] (q3r) -- (q8);
			
			\draw[-stealth, line width=1pt] (q1) -- (q4r);
			\draw[-stealth, line width=1pt] (q4r) -- (q7);
			
			\draw[-stealth, line width=1pt] (q1) -- (q3);
			\draw[-stealth, line width=1pt] (q4r) -- (q4m);
			\draw[-stealth, line width=1pt] (q7) -- (q10);
			
			\draw[-stealth, line width=1pt] (q4m) -- (q6);
			\draw[-stealth, line width=1pt] (q10) -- (q11);
			
			\draw[-stealth, line width=1pt] (q3r) -- (q4m);
			\draw[-stealth, line width=1pt] (q8) -- (q10);
			
			\node[left=-2pt of q4] {$5$};
			\node[left=-2pt of q6] {$6$};
			\node[left=-2pt of q11] {$11$};
			
			\node[above left=-2pt of q3] {$3$};
			\node[above left=-2pt of q4m] {$4$};
			\node[above left=-2pt of q10] {$10$};
			
			\node[below left=-2pt of q1] {$1$};
			\node[below left=-2pt of q4r] {$4$};
			\node[below left=-2pt of q7] {$7$};
			
			\node[right=-2pt of q2] {$2$};
			\node[right=-2pt of q3r] {$3$};
			\node[right=-2pt of q8] {$8$};
			
			\node at (1.33,-1) {$\quiv(P,C),\; d(P,C)$};
		\end{scope}
		
	\end{tikzpicture}
	\caption{Four poset structures with $n=12$}
	\label{fig:four-posets}
\end{figure}

Given a multichain $C\in \multichains(L(P, n))$, we view $P\times C\subseteq
P\times L(P,n)$ as a subposet. Let $\mathsf{Q}(P, C)$ be the quiver on $P\times
C$ with arrows $x\to y$ if $x$ covers $y$ in $P\times C$. Thus, $\mathsf{Q}(P,
C)$ is the product of a graphical forest poset $P$ with a path $C$. As directed
graphs, however, the orientation of edges in $\quiv(P,C)$ is reversed from the
Hasse diagram of~$P\times C$. Furthermore, let
\begin{align}\label{eqn:induced-dimension}
	d(P,C): P\times C &\longrightarrow \N_0, \qquad (x, v) \longmapsto v_x.
\end{align}
Using~\eqref{eqn:Gamma} and~\eqref{eqn:no-distinguished}, we set
\begin{align}\label{eqn:Phi-is-Gamma}
	\Phi_{C}(Y) &= \Gamma_{\quiv(P, C), n, d(P,C)}(Y).
\end{align}
For $\xi \in \Hom(P,\mathcal{P}_n)$, define
\begin{align}\label{eqn:alpha-induced}
	\quiv(\xi) &= \quiv(P,h_n^{-1}(\xi)) & d(\xi) &= d(P, h_n^{-1}(\xi)) .
\end{align}
An example with the various poset structures we consider simultaneously is seen
in Figure~\ref{fig:four-posets}. The following lemma is immediate
from Lemma~\ref{lem:bijection-reduced} and~\eqref{eqn:alpha-induced}.

\begin{lem}\label{lem:Grassmann-reduction}
	Let $\xi,\rho\in\Hom(P,\mathcal{P}_n)$ with $\rho$ the reduced
	homomorphism of $\xi$. Let $M_{\xi}$ and $M_{\rho}$ be the
	$\F_q^n$-id-thick representation of $\quiv(\xi)$ and $\quiv(\rho)$,
	respectively. There is a bijection between
	$\mathrm{Gr}_{d(\xi)}(M_\xi)$ and $\mathrm{Gr}_{d(\rho)}(M_\rho)$.
\end{lem}

For $\xi\in\Hom(P,\mathcal{P}_n)$, let $\lri_{\xi} = \lri/\mfp^{\max(\xi)}$, so
that $\lri_{\xi}^n$ has type $(\max(\xi)^{(n)})$ in $\lri^n$. Write
$\quiv^{\mathrm{op}}$ for the quiver obtained from $\quiv$ by reversing the
arrows; define $P^{\mathrm{op}}$ similarly, so $\quiv(P^{\mathrm{op}}) =
\quiv(P)^{\mathrm{op}}$. We define $\mathcal{M}_P(\lri_{\xi}^n)$ to be the set
of $P$-tuples $N=(N_x)_{x\in P}$ of $\lri_{\xi}$-submodules $N_x\leq
\lri_{\xi}^n$ such that $\Lambda_x\leq \Lambda_y$ whenever $x\geq_P y$ in~$P$.
Therefore, $\mathcal{M}_P(\lri_{\xi}^n)$ is the set of subrepresentations of
$\quiv(P)^{\mathrm{op}}$, and we define
\[ 
	\mathcal{M}_{\xi}(\lri_{\xi}^n) = \left\{N\in \mathcal{M}_P(\lri_{\xi}^n) ~\middle|~ \forall x\in P,\ \lambda(N_x) = \xi(x) \right\}.
\]

\begin{remark}\label{rem:singleton-chain}
	If $\max(\xi) = 1$, so that $h_n^{-1}(\xi)$ is a chain with one
	element (see~\eqref{eqn:phi-def}), then $\lri_{\xi}\cong\F_q$ and
	$\xi$ effectively records dimensions of the various subspaces for
	$N\in\mathcal{M}_{\xi}(\lri_{\xi}^n)$. In other words, there is a
	bijection between $\mathcal{M}_{\xi}(\lri_{\xi}^n)$ and
	$\mathrm{Gr}_{d(\xi)}(M_{n,q})$ for the $\F_q^n$-id-thick
	representation $M_{n,q}$ of the quiver~$\quiv(\xi)$.
\end{remark}

By taking the Pontryagin dual (equivalently Matlis dual in our case) of finite
quotients, we can work with finite submodules of finite $\lri$-modules. We note
that if $\Lambda=(\Lambda_x)_{x\in P}$ is a finite-index subrepresentation of
the $\lri^n$-id-thick representation of $\quiv(P)$, then by duality,
$(\Hom_{\lri}(\lri^n/\Lambda_x, K/\lri))_{x\in P}$ is an $\lri$-representation
of $\quiv(P)^{\mathrm{op}}$. 

\begin{lem}\label{lem:infinite-to-finite}
	For $\xi\in\Hom(P,\mathcal{P}_n)$, there is a bijection $\psi_{\xi} :
	\mathcal{L}_{\xi}(\lri^n)\to \mathcal{M}_{\xi}(\lri_{\xi}^n)$ such that
	$(\psi_{\xi}(\Lambda))_x \cong \lri^n/\Lambda_x$ for all $x\in P$ and
	$\Lambda\in \mathcal{L}_{\xi}(\lri^n)$.
\end{lem}

For an $\lri$-module $M$ and $k\in \N_0$, let 
\begin{align*}
	\mathrm{Ann}_M(\mfp^k) &= \{m\in M ~|~ \mfp^k m = 0 \}.
\end{align*}
For each $k\in \N$, observe that $M\mapsto \mfp^k M$ and $M\mapsto
\mathrm{Ann}_M(\mfp^k)$ are endo-functors on the category of $\lri$-modules with
$\lri$-linear homomorphisms. We define a descending series of submodules of a
finite $\lri$-module $M$: for each $i\in \N$, 
\begin{align}\label{eqn:Ann-def}
	A_i(M) &= \mathrm{Ann}_{\mfp^{i-1} M}(\mfp) \subseteq \mathrm{Ann}_M(\mfp).
\end{align}
Since $\mathfrak p^iM\subseteq\mathfrak p^{i-1}M$ for all
$i\in\mathbb N$, it follows that
$\mathfrak A_{i+1}(M)\subseteq\mathfrak A_i(M)$. Observe
that $\mathrm{Ann}_M(\mfp)$ can be viewed as an $\F_q$-vector space and
$A_i(M)$ a subspace for each $i\in \N$.

\begin{lem}\label{lem:finite-mods-flags} The type of a finite $\lri$-module $M$ is conjugate to the partition
	\begin{align*}
		\left(\dim_{\F_q}A_{i}(M)\right)_{i\in\N} .
	\end{align*}
\end{lem}

\begin{proof}
	Observe that $\rk(M)=\dim_{\F_q}A_1(M)$. Suppose $M$ has type
	$\lambda$. Since the type of $\mfp^{i-1}M$ is $(\max(\lambda_j - i + 1,
	0))_{j\in \N}$ and $A_j(\mfp^k M) = A_{j+k}(M)$ for all
	$j,k\in\N$,
	\begin{align*}
		\dim_{\F_q}A_i(M) = \rk(\mfp^{i-1}M) &= \#\{j\in \N ~|~
		\lambda_j\geq i\} = \lambda_{i}'. \qedhere
	\end{align*}
\end{proof}

Now we assume that $P$ is a graphical forest poset, and we fix some notation to
be used for the following three lemmas. Let $\xi\in \Hom(P, \mathcal{P}_n)$, and
we set 
\begin{align*}
	\mathcal{X}_{\xi} &= \mathcal{X}_{\quiv(\xi), n, d(\xi)},
\end{align*}
where the right side is the $\Z$-scheme from
Proposition~\ref{prop:smooth-example} with $\quiv(\xi)$ and $d(\xi)$ defined
in~\eqref{eqn:alpha-induced}. Thus, $\mathcal{X}_{\xi}$ is the defining
$\Z$-scheme for the quiver Grassmannian $\mathrm{Gr}_{d(\xi)}(M_{n,q})$ of the
$\F_q^n$-id-thick representation $M_{n,q}$ of $\quiv(\xi)$. We identify the
points of $\mathcal{X}_{\xi}(\F_q)$ with $\mathrm{Gr}_{d(\xi)}(\F_q)$, and the
points of  $\mathcal{X}_{\xi}(\lri_{\xi})$ with their lifts
$(\widehat{U}_{(x,c)})_{(x,c)\in Q_0}$ where $\widehat{U}_{(x,c)}\leq
\lri_{\xi}^n$ is a free $\lri_{\xi}$-module of rank $d_{(x,c)}$. Write $C=
h_n^{-1}(\xi)$ whose members are $v^{(1)}\trianglelefteq \cdots \trianglelefteq
v^{(\ell)}$, so $\ell=\max(\xi)$. We write $(x,v^{(i)})\in Q_0$ as $(x,i)$.
Define
\begin{equation}\label{eqn:main-map}
	\begin{split}
		\Omega_{\xi}: \mathcal{X}_{\xi}(\lri_{\xi}) &\longrightarrow
		\mathcal{M}_{\xi}(\lri_{\xi}^n), \\ 
		\left(\widehat{U}_{(x,i)}\right)_{(x,i)\in Q_0} &\longmapsto \left(\sum_{k=1}^{\ell}\mfp^{\ell-k} \widehat{U}_{(x,k)} \right)_{x\in P} . 
	\end{split}
\end{equation}
We define another map of sets using the $\F_q^n$-id-thick representation
$M_{n,q}$ of~$\quiv(\xi)$: 
\begin{equation}\label{eqn:near-inverse}
	\begin{split}
		\Psi_{\xi} : \mathcal{M}_{\xi}(\lri_{\xi}^n) &\longrightarrow
		\mathrm{Gr}_{d(\xi)}(M_{n,q}), \\ 
		\left(N_x\right)_{x\in P} &\longmapsto \left(A_i(N_x)\right)_{(x,i)\in Q_0} .
	\end{split}
\end{equation}

\begin{lem}\label{lem:Omega-Xi-defined} 
	The map $\Omega_{\xi}$
	from~\eqref{eqn:main-map} is well defined, and $\Psi_{\xi}\circ\Omega_{\xi}
	$ is the reduction modulo $\mfp$ map.
\end{lem}

\begin{proof}
	First we prove that $\Omega_{\xi}$ is well defined. Assume that $N=(N_x)_{x\in P}$ is in the image of $\Omega_{\xi}$.
	We show that each $N_x$ has type $\xi(x)\in\mathcal{P}_n$.
	By Lemma~\ref{lem:finite-mods-flags}, it suffices to show that for each $i\in
	[\ell]$, 
	\begin{align}\label{eqn:N_x-type}
		\dim_{\F_q}(A_i(N_x)) &= \xi_i'(x).
	\end{align}
	It follows from~\eqref{eqn:Ann-def} and~\eqref{eqn:main-map} that
	\begin{equation}\label{eqn:A_i} 
		A_i(N_x) = \mfp^{\ell-1}\widehat{U}_{(x,i)}.
	\end{equation}
	Hence $\dim_{\F_q}A_i(N_x)=d_{(x,i)} = v_x^{(i)} =
	\xi_i'(x)$, so~\eqref{eqn:N_x-type} holds. Because each
	$\widehat{U}_{(x,i)}$ is a lift for $(x,i)\in Q_0$, it follows that $N \in
	\mathcal{M}_{\xi}(\lri_{\xi}^n)$, so $\Omega_{\xi}$ is well defined. 
	
	Now we prove the second claim. By Lemma~\ref{lem:finite-mods-flags},
	$\Psi_{\xi}$ is well defined.  Suppose $(U_{(x,i)})_{(x,i)\in
		Q_0}\in \mathrm{Gr}_{d(\xi)}(M_{n,q})$, and
	$N=\Omega_{\xi}((\widehat{U}_{(x,i)}))$. It follows, essentially
	from~\eqref{eqn:A_i}, that
	\[ 
	\Psi_{\xi}(N) = \left(U_{(x,i)}\right)_{(x,i)\in Q_0}.
	\]
	Hence the lemma follows.
\end{proof}

A consequence of Lemma~\ref{lem:Omega-Xi-defined} is that $\Psi_{\xi}$ is
surjective. We summarize the content of
Lemma~\ref{lem:Omega-Xi-defined} in the following commutative diagram.
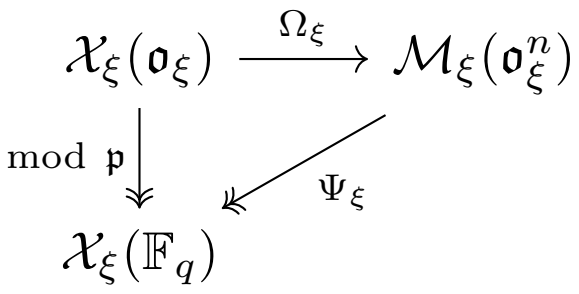
\[
\begin{tikzcd}
	\mathcal{X}_{\xi}(\lri_{\xi}) \arrow[r, "\Omega_{\xi}"]
	\arrow[d, two heads, "\mathrm{mod}~\mfp", swap] & \mathcal{M}_{\xi}(\lri_{\xi}^n)
	\arrow[dl, two heads, "\Psi_{\xi}"] \\ 
	\mathcal{X}_{\xi}(\F_q) 
\end{tikzcd}
\]

For $\lambda, \mu\in \mathcal{P}_n$ with $\mu\subseteq \lambda$, we define
\begin{align*}
	\beta_{\lambda,\mu} &= \sum_{k\in\N}  \mu_{k+1}'(\lambda_k'-\mu_k'),
\end{align*}
which essentially counts the number of free parameters (i.e.\ choices of
complements) in the formula for the number $B_{\lambda,\mu}$ of
$\lri$-submodules of type $\mu$ in an $\lri$-module of type $\lambda$, namely,
\begin{align}\label{eqn:Birkhoff}
	B_{\lambda,\mu} &= q^{\beta_{\lambda,\mu}} \prod_{k=1}^{\lambda_1} \binom{\lambda_k' - \mu_{k+1}'}{\mu_k' - \mu_{k+1}'}_q;
\end{align}
see~\cite[Lem.~1.4.1]{Butler/94}.

Recall that $\ell=\max(\xi)$; let $\rho = (\ell^{(n)}) =
\lambda(\lri_{\xi}^n)\in\mathcal{P}_n$. For $x\in P$ with distinguished neighbor
$y\in P$, define 
\begin{align*}
	\beta_{\xi,x}^{\circ} &= \beta_{\rho,\xi(x)}, & 
	\beta_{\xi,x}^{-} &= \beta_{\xi(y), \xi(x)}, & 
	\beta_{\xi,x}^{+} &= \beta_{\rho,\xi(x)} - \beta_{\rho,\xi(y)} +
	\beta_{\xi(x),\xi(y)} , 
\end{align*}
and 
\begin{align}\label{eqn:beta-alpha}
	\beta_{\xi} &= \sum_{x\in D} \beta_{\xi,x}^{\circ} + \sum_{x\in N^-(D)}
	\beta_{\xi, x}^{-} + \sum_{x\in N^+(D)} \beta_{\xi,x}^{+} . 
\end{align}
In the following lemma, we consider local contributions to the fiber
cardinalities. Its proof is essentially one part of the proof for the
$B_{\lambda,\mu}$-formula.

\begin{lem}\label{lem:fiber-sizes}
	The cardinalities of the $\Psi_{\xi}$-fibers are $q^{\beta_{\xi}}$.
\end{lem}

\begin{proof}
	We apply the same key idea of the proof of
	Proposition~\ref{prop:smooth-example} (see Remark~\ref{rem:key}): from flags
	of subspaces, we construct submodules of $\lri_{\xi}^n$ starting with the
	distinguished vertex and moving out radially. Let $(U_{(x,i)})_{(x, i)\in
	Q_0}$ correspond to a point of $\mathcal{X}_{\xi}(\F_q)$. 

	We start with a distinguished vertex $u$ of $\mathsf{F}$. By a standard
	argument for~\eqref{eqn:Birkhoff}, the flag of subspaces 
	\[ 
		\F_q^n \supseteq U_{(u,1)} \supseteq U_{(u, 2)} \supseteq \cdots \supseteq U_{(u, \ell)}
	\]
	gives rise to $q^{\beta_{\xi,u}^{\circ}}$ submodules of $\lri_{\xi}^n$ of
	type $\xi(u)$. Let $N_u$ be one such submodule. 

	Suppose $x\in N^{-}(u)$ with distinguished vertex $y$ and $N_y$ is a
	submodule of $\lri_{\xi}^n$ of type $\xi(y)$. By construction we have
	$U_{(x,i)}\supseteq U_{(x,i+1)}$ for all $i\in [\ell-1]$ and
	$U_{(y,j)}\supseteq U_{(x,j)}$ for all $j\in [\ell]$. Again by the same
	argument as above, this flag of subspaces, $(U_{(x,i)})$, gives rise to a
	$q^{\beta_{\xi,x}^-}$ submodules of $N_y$ of type $\xi(x)$.

	Lastly, we suppose $x\in N^{+}(u)$ with distinguished vertex $y$ and $N_y$
	is a submodule of $\lri_{\xi}^n$ of type $\xi(y)$. Here, we need a submodule
	$N_x$ of $\lri_{\xi}^n$ of type $\xi(x)$ containing $N_y$, namely,
	$N_y\subseteq N_x \subseteq \lri_{\xi}^n$. By construction we have
	$U_{(x,i)}\supseteq U_{(x,i+1)}$ for all $i\in [\ell-1]$ and
	$U_{(y,j)}\subseteq U_{(x,j)}$ for all $j\in [\ell]$. By the same arguments
	as above, the flags $(U_{(x,i)})$ and $(U_{(y,i)})$ give rise to
	$q^{\beta_{\rho,\xi(x)} + \beta_{\xi(x), \xi(y)}}$ pairs of submodules $N_x$
	and $N_y$ of $\lri_{\xi}^n$ of types $\xi(x)$ and $\xi(y)$, respectively. We
	are overcounting because $N_y$ has already been accounted for previously since
	$y$ is the distinguished neighbor of $x$. Hence, there are
	$q^{\beta_{\xi,x}^+}$ submodules $N_x$ of type $\xi(x)$ such that
	$N_y\subseteq N_x \subseteq \lri_{\xi}^n$. Therefore, the lemma follows. 
\end{proof}

For $\xi\in \Hom(P,\mathcal{P}_n)$, let $\delta_{\xi}$ be the relative dimension
of $\mathcal{X}_{\xi}$ over $\Spec\Z$. Thus, by
Proposition~\ref{prop:smooth-example},
\begin{align}\label{eqn:delta-xi}
	\delta_{\xi} &= 2\langle d(\xi), n - d(\xi) \rangle_{\quiv(\xi)} - \langle d(\xi), n - d(\xi)\rangle_{\widehat{\quiv(\xi)}}.
\end{align}

\begin{lem}\label{lem:q-powers}
We have 
	\begin{align*}
	\beta_{\xi} + \delta_{\xi} &=\sum_{i\in\N}
	\langle n-\xi_i',\xi_i'\rangle_{\quiv(P)}, 
\end{align*}
where $\xi_i'=(\xi_i'(x))_{x\in P}$.
\end{lem}

\begin{proof}
	Because this quantity is additive over connected components, we assume $P$
	is a graphical tree poset with distinguished vertex $u\in P$. It is
	straightforward to show that $\beta_{\xi} = \sum_{i\in \N}\beta_{\xi,i}$,
	with 
	\begin{equation}\label{eqn:beta-pt1}
		\begin{split}
			\beta_{\xi,i} &= \sum_{x\in P} \xi_{i+1}'(x) (n - \xi_i'(x)) - \sum_{x\in N^-(u)} \xi_{i+1}'(x)(n-\xi_i'(n_u(x))) \\
			&\quad -\sum_{x\in N^+(u)} \xi_{i+1}'(n_u(x)) (n - \xi_i'(x)) . 
		\end{split}
	\end{equation}
	
	Let $\quiv = \quiv(\xi)$ and $d=d(\xi)$. We define three kinds of arrows in
	$\widehat{\quiv}=(Q_0,\widehat{Q}_1,\tail,\head)$:
	\begin{itemize}
		\item \emph{poset} arrows: $(x,c) \to (y,c)$ for $x,y\in P$ with $x$
		covering $y$ in $P$ and $c\in h_n^{-1}(\xi)$;
		\item \emph{chain} arrows: $(x,c)\to (x,c')$ for $x\in P$ and
		$c,c'\in h_n^{-1}(\xi)$ with $c$ covering $c'$ in $C$;
		\item \emph{diagonal} arrows: $\widehat{Q}_1\setminus
		Q_1$.
	\end{itemize}Thus, by~\eqref{eqn:beta-pt1},
	\begin{align*}
		\beta_{\xi} &= \sum_{\substack{\alpha\in \widehat{Q}_1 \\ \alpha \text{ chain}}} d_{\tail(\alpha)}(n-d_{\head(\alpha)}) - \sum_{\substack{\alpha\in \widehat{Q}_1 \\ \alpha \text{ diagonal}}} d_{\tail(\alpha)}(n-d_{\head(\alpha)}) . 
	\end{align*}
	Therefore, by~\eqref{eqn:delta-xi},
	\begin{align*}
		\beta_{\xi} + \delta_{\xi} &= \sum_{x\in Q_0} d_x(n-d_x) - \sum_{\substack{\alpha\in \widehat{Q}_1 \\ \alpha\text{ poset}}} d_{\tail(\alpha)}(n-d_{\head(\alpha)}). \qedhere
	\end{align*}
\end{proof}

\subsection{Proof of Theorem~\ref{thmabc:id-thick}}
From Proposition~\ref{prop:smooth-example} and
Lemma~\ref{lem:fiber-sizes}, we have 
\begin{align}\label{eqn:M_alpha-card}
	\#\mathcal{M}_{\xi}(\lri_{\xi}^n) &= q^{\beta_{\xi}}\Gamma_{\quiv(\xi),n,d(\xi)}(q) = q^{\beta_{\xi} + \delta_{\xi}}\Gamma_{\quiv(\xi),n,d(\xi)}(q^{-1})
\end{align}
since $\Gamma_{\quiv(\xi),n,d(\xi)}(X)$ is palindromic. Thus,
by~\eqref{eqn:first-reduc} and~\eqref{eqn:M_alpha-card},
\begin{equation}\label{eqn:part-1}
	\zf{\quiv}{n}{\lri} =  \sum_{\xi\in\Hom(P,\mathcal{P}_n)} \Gamma_{\quiv(\xi), n, d(\xi)}(q^{-1})q^{\beta_{\xi}+\delta_{\xi}} \prod_{x\in P} q^{-|\xi(x)|s_x}, 
\end{equation}
For a chain $C\in\Delta(L(P,n))$, set $\xi_0 = h_n(C)\in\Hom(P,\mathcal{P}_n)$
using~\eqref{eqn:phi-def}. We say $\xi\in\Hom(P,\mathcal{P}_n)$ reduces to
$\xi_0$ if the multichain $h_n^{-1}(\xi)$ reduces to $h_n^{-1}(\xi_0)$ by
removing repetitions. We define
\begin{align}\label{eqn:part-3}
	Z_C(\bm{s}) &= \sum_{\substack{\xi\in\Hom(P,\mathcal{P}_n) \\ \text{$\xi$ reduces to $\xi_0$}}}
	\Gamma_{\quiv(\xi),n,d(\xi)}(q^{-1}) q^{\beta_{\xi} + \delta_{\xi}}\prod_{x\in P} q^{-|\xi(x)|s_x},
\end{align}
so by~\eqref{eqn:part-1} and Lemma~\ref{lem:bijection-reduced},
\begin{equation}\label{eqn:part-2}
	\zf{\quiv}{n}{\lri} = \sum_{C\in \Delta(L(P,n))} Z_C(\bm{s}).
\end{equation}

Now fix a chain $C=\{v^{(1)},\dots, v^{(\ell)}\}$ of $L(P,n)$.  The set of
multichains in $L(P,n)$ that reduce to $C$ is in bijection with $\N^{\ell}$.
Let $\mu=(\mu_1,\dots, \mu_{\ell})\in\N^{\ell}$, so that $(C, \mu)$
determines a multichain $C^+$ of $L(P,n)$, where the term $v^{(i)}$ is
repeated $\mu_i$ times for each $i\in [\ell]$. Let $\xi=h_{n}(C^+)$. By Lemma~\ref{lem:q-powers},
\begin{align}\label{eqn:chain-split}
	\beta_{\xi} + \delta_{\xi} &=\sum_{i\in\N}
	\langle n-\xi_i',\xi_i'\rangle_{\quiv(P)}= \sum_{i=1}^{\ell} \mu_{i}\langle n-v^{(i)}, v^{(i)} \rangle_{\quiv(P)} 
\end{align}
because $\quiv(\xi)\cong \quiv(P\times C^+)^{\mathrm{op}}$ as directed graphs
(cf.~\eqref{eqn:alpha-induced}). From Lemma~\ref{lem:Grassmann-reduction} and
Equations~\eqref{eqn:part-3} and~\eqref{eqn:chain-split} and setting
$\quiv=\quiv(P)$,
\begin{equation}\label{eqn:Z_C-formula}
	\begin{split}
		Z_C(\bm{s}) &= \Phi_C(q^{-1}) \sum_{\mu\in \N^{\ell}}\prod_{i\in [\ell]}\left(q^{\langle n-v^{(i)}, v^{(i)} \rangle_{\quiv} - v^{(i)}\cdot \bm{s}}\right)^{\mu_i} \\
		&= \Phi_C(q^{-1})\prod_{v\in C}\dfrac{q^{\langle n-v, v \rangle_{\quiv} - v\cdot \bm{s}}}{1-q^{\langle n-v, v \rangle_{\quiv} - v\cdot \bm{s}}} . 
	\end{split}
\end{equation}
Equations~\eqref{eqn:part-2} and~\eqref{eqn:Z_C-formula} prove the theorem.\qed

\subsection{Proof of Theorem~\ref{thmabc:topo}}

First we establish the following lemma.
\begin{lem}\label{lem:graded}
	For an arbitrary finite poset $P$ on $m$ elements, all the maximal chains of
	$L(P,n)$ have cardinality $mn$.
\end{lem}

\begin{proof}
	The poset $L_0:=L(P,n)\cup \{(0,\dots, 0)\}$ is a finite lattice. Define 
	\begin{align*}
		r &: L_0 \to [mn]_0, \qquad v \longmapsto mn- \sum_{x\in P}v_x .
	\end{align*}
	If $v$ covers $u$ in $L_0$, then $r(v) = r(u) + 1$, so $r$ is a rank function
	on $L_0$. Hence, every maximal chain from $(n,\dots,n)$ to $(0,\dots,0)$ has
	the same cardinality: $mn+1$.
\end{proof}

Recall from Proposition~\ref{prop:smooth-example} that $\mathcal{X}_{\quiv,n,d}$
is the defining $\Z$-scheme for the quiver Grassmannian for the $\Z^n$-id-thick
representation of $\quiv$, the product of a forest quiver and a path, of rank
$n$ with dimension vector $d$. For $C\in\Delta(L(P,n))$, we write
\begin{align}\label{eqn:X_C}
	\mathcal{X}_C &= \mathcal{X}_{\quiv(P,C), n, d(P, C)},
\end{align}
cf.~\eqref{eqn:Phi-is-Gamma}. By Proposition~\ref{prop:smooth-example}, $\mathcal{X}_C$ is smooth and projective for all $C\in\Delta(L(P,n))$, so for $\xi = h_n(C)$, see~\eqref{eqn:phi-def},
\begin{align}\label{eqn:scheme-count}
	\Phi_C(q^{-1}) &= \#\mathcal{X}_C(\F_q) q^{-\delta_\xi}.
\end{align}
Set $\quiv = \quiv(P)$, and for $m=\#P$, we define
\begin{align}\label{eqn:W_C}
	W_C(X, \bm{T}) &= (1 - X^{-1})^{mn} X^{-\delta_{h_n(C)}} \prod_{v\in C} \dfrac{X^{\langle n-v,v\rangle_{\quiv}}\bm{T}^{v}}{1-X^{\langle n-v,v\rangle_{\quiv}}\bm{T}^{v}} \in \Q(X,\bm{T}). 
\end{align}
Therefore, by~\eqref{eqn:scheme-count} and
Theorem~\ref{thmabc:id-thick},
\begin{equation}\label{eqn:Denef}
	\zf{\quiv}{n}{\lri} = \sum_{C\in\Delta(L(P,n))} \#\mathcal{X}_C(\lri/\mfp) \left(\dfrac{W_C(q, (q^{-s_x})_{x\in P})}{(1 - q^{-1})^{mn}}\right).
\end{equation}
Because chains $C$ of $L(P,n)$ have cardinality at most $mn$ by
Lemma~\ref{lem:graded}, it follows that $W_C$ is contained in what Rossmann
calls $\mathbf{M}$, cf.~\cite[Def.~5.2]{Rossmann:top-zf}. (To oversimplify
slightly, this means that the smallest exponent of $(q-1)$ in $W_C$ as a Laurent
series in $q-1$ is non-negative.) Equation~\eqref{eqn:Denef} expresses $(1 -
q^{-1})^{mn}\zf{\quiv}{n}{\lri}$ as a local zeta function of \emph{Denef type}
in the sense of~\cite[Thm.~5.16]{Rossmann:top-zf}. Hence,
by~\cite[Thm~5.12(iii)]{Rossmann:top-zf},
\begin{align}\label{eqn:top-almost}
	\zftop{\quiv}{n} &= \sum_{C\in\Delta(L(P,n))} \chi(\mathcal{X}_C(\C)) \left\lfloor W_C(q, (q^{-s_x})_{x\in P})\right\rfloor ,
\end{align}
where $\lfloor \cdot \rfloor$ is reduction modulo $q-1$;
see~\cite[Not.~5.3]{Rossmann:top-zf}. Thus, for $C\in \Delta(L(P,n))$,
(cf.~\cite[Ex.~5.4]{Rossmann:top-zf})
\begin{equation}\label{eqn:W-reduced}
	\begin{split}
		\left\lfloor W_C(q, (q^{-s_x})_{x\in P})\right\rfloor &= \left\lfloor (1 - q^{-1})^{mn - \# C}\right\rfloor\prod_{v\in C} \left\lfloor \dfrac{1 - q^{-1}}{1 - q^{\langle n-v,v\rangle_{\quiv}- v\cdot \bm{s}}} \right\rfloor \\
		&= \left\lfloor (1 - q^{-1})^{mn - \# C}\right\rfloor\prod_{v\in C} \dfrac{-1}{\langle n-v,v\rangle_{\quiv} - v\cdot \bm{s}} .
	\end{split}
\end{equation}
Because $\left\lfloor (1 - q^{-1})^{mn - \# C}\right\rfloor = 0$ whenever $\# C
< mn$, it follows by Lemma~\ref{lem:graded} and~\eqref{eqn:W-reduced} that
$\left\lfloor W_C(q, (q^{-s_x})_{x\in P})\right\rfloor$ is non-zero if and only
if $C$ is a maximal chain. Therefore,
by~\eqref{eqn:top-almost},~\eqref{eqn:W-reduced}, and
Remark~\ref{rem:Euler-char}, 
\begin{align*}
	\zftop{\quiv}{n} &= \Igusatopplain{P}{n}\left((v \cdot
	\bm{s} - \langle n-v,v\rangle_{\quiv})_{v\in L(P,n)}\right).
\end{align*}

For the statement on the total degree in $\bm{s}$, we write $\zftop{\quiv}{n} =
f(\bm{s})/g(\bm{s})$ for polynomials
\begin{equation*}
	\begin{split}
		f(\bm{s}) &= \sum_{C}\Phi_C(1) \prod_{v\in L(P,n)\setminus C} (v \cdot \bm{s} - \langle n-v,v\rangle_{\quiv}) \in \Z[\bm{s}], \\
		g(\bm{s}) &= \prod_{v\in L(P,n)}(v\cdot \bm{s} - \langle n-v,v\rangle_{\quiv}) \in \Z[\bm{s}],
	\end{split}
\end{equation*}
where $C$ runs over all maximal chains of $L(P,n)$.  Let $N = \# L(P,n)$.
Because $\Phi_C(1)\in \N$ for all $C\in \Delta(L(P,n))$ and $v\in \N_0^P$ for
all $v\in L(P,n)$ and all maximal chains have cardinality $mn$ by
Lemma~\ref{lem:graded}, the degrees of $f$ and $g$ are $N-mn$ resp.\ $N$. This
concludes the proof of Theorem \ref{thmabc:topo}. \qed

\subsection{Proof of Theorem~\ref{thmabc:redu}}

By Theorem~\ref{thmabc:id-thick} and essentially~\eqref{eqn:part-1}, we have
\begin{align*}
	\zfred{\quiv}{n} &= \sum_{C\in\multichains(L(P,n))} \Phi_C(1) \prod_{v\in C}\bm{t}^{v}.
\end{align*}
Thus, it remains to prove
\begin{align}\label{eqn:P-partitions-conjugation}
	\sum_{C\in\multichains(L(P,n))} \Phi_C(1) \prod_{v\in C}\bm{t}^{v} &= \left(\sum_{\sigma} \bm{t}^\sigma\right)^n= \mathrm{F}_P(\bm{t})^n,
\end{align}
where the $\sigma$-sum runs over all  $P$-partitions.

One way of interpreting the value of $\Phi_C(1)$, for $C \in
\multichains(L(P,n))$, is by considering the analogous problem but with subsets
of $[n]$ (instead of subspaces of $\F_q^n$) with inclusion relations given by
$\quiv=\quiv(P,C)$ and cardinalities by $d(P,C)$. Thus, there are $\Phi_C(1)$
ways to choose the subsets $I_{(x,c)}\subseteq [n]$ for $(x,c)\in Q_0$. We
establish a bijection between such a configuration of subsets
$(I_{(x,c)})_{(x,c)\in Q_0}$ of $[n]$ and an $n$-tuple $(\sigma^{(1)},\dots,
\sigma^{(n)})$ of $P$-partitions, where the subset configuration associated with
the empty (multi-)chain maps to the $n$-tuple of the constant function $0$.

Suppose we have such a configuration of subsets $(I_{(x,c)})_{(x,c)\in Q_0}$ of
$[n]$. We construct $\sigma^{(i)} : P \to \N_0$ for each $i\in [n]$ as follows:
for $x\in P$, set
\begin{align}\label{eqn:n-P-partitions}
	\sigma^{(i)}_x &= \#\{\!\{ c\in C ~|~ i\in I_{(x,c)} \}\!\},
\end{align}
where the cardinality is counted with multiplicity. We claim that each
$\sigma^{(i)}$ is a $P$-partition for $i\in [n]$. To that end, let $x,y\in P$
with $x\leq y$. Thus for all $c\in C$, we have $I_{(x,c)}\supseteq I_{(y,c)}$.
Hence, $\sigma^{(i)}_x \geq \sigma^{(i)}_y$, so $\sigma^{(i)}$ is a
$P$-partition.

Now suppose we have an $n$-tuple $(\sigma^{(1)},\dots, \sigma^{(n)})$ of
$P$-partitions. We construct a configuration of subsets, whose
cardinalities yield a multichain $C$ of $L(P,n)$. Set
\begin{align*}
	\ell &= \max\left\{\sigma^{(i)}_x \in \N_0 ~\middle|~ i\in [n],\ x\in P\right\} \in \N.
\end{align*}
For each $i\in [\ell]$ and $x\in P$, define 
\begin{align}\label{eqn:J-sets}
	J_{(x,i)} &= \left\{j\in [n] ~\middle|~ \sigma^{(j)}_x \geq i \right\}, & v^{(i)}_x &= \# J_{(x,i)} . 
\end{align}
It is clear that $J_{(x,i+1)}\subseteq J_{(x,i)}$ for all $x\in P$ and $i\in
[\ell-1]$. Let $x,y\in P$ with $x\leq y$ and $i\in [\ell]$. Since $\sigma^{(j)}$
is a $P$-partition, $\sigma^{(j)}_x\geq \sigma^{(j)}_y$ for each $j\in [n]$.
This implies that $J_{(x,i)}\supseteq J_{(y,i)}$. Hence,
$v^{(i)}=(v_x^{(i)})_{x\in P}\in L(P,n)$ and $v^{(1)}\trianglelefteq \cdots
\trianglelefteq v^{(\ell)}$ is a multichain $C$ of $L(P,n)$. Moreover,
$(J_{(x,i)})_{(x,v^{(i)})\in Q_0}$ is a subset configuration for $\quiv(P,C)$
with cardinality vector $d(P,C)$.

Lastly, we prove that the two constructions are inverse to one another. Starting
with a subset configuration $(I_{(x,c)})$, define $(\sigma^{(1)}, \dots,
\sigma^{(n)})$ via~\eqref{eqn:n-P-partitions}. We show that the subset
configuration obtained from $(\sigma^{(1)}, \dots, \sigma^{(n)})$ is equal to
$(I_{(x,c)})$. Observe 
\begin{align*}
	\ell &= \max\left\{\#\{\!\{c\in C ~|~ i\in I_{(x,c)}\}\!\} ~\middle|~ i\in [n],\ x\in P \right\} = \# C,
\end{align*}
where the multiset cardinalities are counted with multiplicity. Write the
members of $C$ as $v^{(1)} \trianglelefteq \cdots \trianglelefteq v^{(\ell)}$.
For $x\in P$ and $i\in [\ell]$ and using~\eqref{eqn:J-sets},
\begin{align*}
	J_{(x,i)} = \{j\in [n] ~|~ \sigma^{(j)}_x \geq i\} &= \{j\in [n] ~|~ \#\{k\in [\ell] ~|~ j\in I_{(x,v^{(k)})}\} \geq i\} \\
	&= \{j\in [n] ~|~ \max\{k\in [\ell] ~|~ j\in I_{(x,v^{(k)})}\} \geq i\} = I_{(x,v^{(i)})} . 
\end{align*}
Starting with an $n$-tuple $(\sigma^{(1)},\dots, \sigma^{(n)})$ of
$P$-partitions, define a multichain $C$ of $L(P,n)$ and a subset configuration
$(J_{(x,i)})$ of $\quiv(P,C)$ with cardinality vector $d(P,c)$
via~\eqref{eqn:J-sets}. With this and using~\eqref{eqn:n-P-partitions}, we
define an $n$-tuple $(\widetilde{\sigma}^{(1)},\dots, \widetilde{\sigma}^{(n)})$
of $P$-partitions. For $i\in [n]$ and $x\in P$,
\begin{align*}
	\widetilde{\sigma}^{(i)}_x = \#\{\!\{ k\in [\ell] ~|~ i\in J_{(x,k)} \}\!\} &= \#\{\!\{ k\in [\ell] ~|~ i\in \left\{j\in [n] ~\middle|~ \sigma^{(j)}_x \geq k \right\} \}\!\} \\
	&= \#\{\!\{ k\in [\ell] ~|~ \sigma^{(i)}_x \geq k\}\!\} = \sigma^{(i)}_x.
\end{align*}
Therefore, both constructions are inverse to one another.
Hence,~\eqref{eqn:P-partitions-conjugation} holds, and the theorem is
proved.\qed

\subsection{Proof of Theorem~\ref{thm:coincidence}}

The second equality is routine; see~\cite[Ex.~3.5.4]{Stanley:Vol1}. By
Theorem~\ref{thmabc:redu}, $\zcred{\quiv}{n} = (\mathrm{G}_P(t))^n$. Therefore,
\begin{align}\label{eqn:fundamental-univariate}
	\lim_{t\to 1}(1-t)^{mn} \zcred{\quiv}{n} &=  \left(\dfrac{e(P)}{m!} \right)^n . 
\end{align}

It remains to prove the first equality; by~\eqref{eqn:fundamental-univariate},
it suffices to show 
\begin{align}\label{eqn:coincidence}
	\sum_C \dfrac{\Phi_C(1)}{\prod_{v\in C}|v|} &= \dfrac{e(P^{(n)})}{(mn)!} , 
\end{align}
where the sum runs over all maximal chains $C$ of $L(P,n)$ and $|v| = \sum_{x\in
P}v_x$. For each maximal chain $C$ of $L(P,n)$ it follows from
Lemma~\ref{lem:graded} that $\prod_{v\in C}|v| = (mn)!$.
Thus,~\eqref{eqn:coincidence} is equivalent to 
\begin{align}\label{eqn:final-boss}
	\sum_C \Phi_C(1) &= e(P^{(n)}) . 
\end{align}
It is clear that the expression on the left in~\eqref{eqn:final-boss} counts the
cardinality of the set $\mathscr{S}_{P,n}$ of all the ways to assign subsets of
$[n]$ to the elements of $P$ with cardinalities and containment relations given
by $d(P,C)$ and $\quiv(P,C)$, respectively, for a maximal chain $C$ of $L(P,n)$;
cf.\ Remark~\ref{rem:Euler-char}. We show that $\mathscr{S}_{P,n}$ is in
bijection with $\mathbb{L}(P^{(n)})$.

Let $C$ be a maximal chain of $L(P,n)$ and $\quiv =\quiv(P,C)$. Write the
members of $C$ as $v^{(1)} \trianglelefteq \cdots \trianglelefteq v^{(mn)}$, and
$(x,v^{(i)})\in Q_0$ as $x_i$. Let $S=(S_{x_i})_{x_i\in
	Q_0}\in\mathscr{S}_{P,n}$ so that $S_{x_i}\subseteq [n]$, $\# S_{x_i} =
d_{x_i}$, $S_{x_{i+1}}\subseteq S_{x_i}$, and $S_{y_i}\subseteq S_{x_i}$
whenever $x\leq y$ in $P$. Because $C$ is maximal, for each $(j,x)\in P^{(n)}$, there exists a unique $i\in [mn]$ such that 
\begin{align*}
	v^{(i)}_y - v^{(i+1)}_y &= \begin{cases}
		1 & \text{if } y = x, \\
		0 & \text{otherwise},
	\end{cases}
\end{align*}
and $S_{x_i}\setminus S_{x_{i+1}} = \{j\}$. Let $\tau_S : P^{(n)} \to [mn]$ be
given by $(j,x)\mapsto i$. By construction it is an order-reversing bijection,
so 
\begin{align*}
	\sigma_S &: P^{(n)} \to [mn], \qquad (j,x) \mapsto mn-\tau_S(j,x) + 1
\end{align*}
is therefore a linear extension of $P^{(n)}$. Thus, we have defined a function 
\begin{align*}
	\Sigma : \mathscr{S}_{P,n} &\longrightarrow \mathbb{L}(P^{(n)}),  \qquad S \longmapsto \sigma_{S}.
\end{align*}

Let $\sigma\in \mathbb{L}(P^{(n)})$. First we define a maximal chain $C$ of
$L(P,n)$ from $\sigma$ as follows: set $v^{(1)}=(n,\dots, n)$ and for $i\in
[mn-1]$ and $x\in P$,
\begin{align*}
	v^{(i+1)}_x &= \begin{cases}
		v_x^{(i)} - 1 & \text{if }\exists j\in [n],\ \sigma^{-1}(mn-i+1) = (j,x), \\
		v_x^{(i)} & \text{otherwise}.
	\end{cases}
\end{align*}
Thus, $C = \{v^{(1)}, \dots, v^{(mn)}\}\in \Delta(L(P,n))$. Similarly, we define subsets of $[n]$ via 
\begin{align*}
	S_{(x,v^{(i+1)})} &= \begin{cases}
		S_{(x,v^{(i)})}\setminus\{j\} & \text{if }\sigma^{-1}(mn-i+1) = (j,x), \\
		S_{(x,v^{(i)})} & \text{otherwise},
	\end{cases}
\end{align*}
for $i\in [mn-1]$ and $x\in P$. Hence, $S_{\sigma} =
(S_{(x,v^{(i)})})\in\mathscr{S}_{P,n}$, and $\Sigma^{-1}$ is given by $\sigma
\mapsto S_{\sigma}$. Thus,~\eqref{eqn:final-boss} holds and the theorem follows.
\qed

\section{Conjectures}\label{sec:conjectures}

The poset $P$ satisfies the \define{$\delta$-chain condition} if for
all $x\in P$, all maximal chains of the poset $\{y\in P ~|~ y\geq x\}$
have the same length.  For $x\in P$, write $\delta(x)\in\N_0$ for the
maximal length $\ell$ of a chain $x=x_0<x_1<\cdots <x_{\ell}$ of
$P$. Define
\begin{align*}
	\delta(P) &= \sum_{x\in P} \delta(x) \in \N_0.
\end{align*}
The $\delta$-chain condition is a key property for
self-reciprocity; cf.\ \cite[Thm.~3.15.16]{Stanley:Vol1} and~\cite{LV/23}.

We state some conjectures on local and topological zeta functions associated
with finite posets that are analogs or specializations of long-standing
conjectures concerning features of zeta functions from enumerative algebra. As
before, $\#P=m$ and $n\in\N$. Recall from~\eqref{eqn:ZF-o^n} the definition of
$\zeta_{\lri^n}(s)$, whose topological analog is 
\begin{align*}
	\zeta_{\lri^n}^{\mathrm{top}}(s) &= \prod_{i=0}^{n-1} (s-i)^{-1} . 
\end{align*}

\begin{conj}[Local]\label{conj:pad} 
	Let $\quiv=\quiv(P)$ be a forest quiver.
	\begin{enumerate}[label=$(\roman*)$, ref=$(\roman*)$]
		\item\label{conj-part:q-deg} The degree of $q$ in
		$\zc{\quiv}{n}{\lri}$ is $-m \binom{n}{2}$.
		\item\label{conj-part:t-deg} The degree of $q^{-s}$ in $\zc{\quiv}{n}{\lri}$ is
		$-n(\delta(P) + m)$.
		\item\label{conj-part:pad-alg-residue} $\zc{\quiv}{n}{\lri}$ has a
		pole at $s=0$ of order $m$ and
		\begin{align*}
			\lim_{s\to 0}\dfrac{\zc{\quiv}{n}{\lri}}{\zeta_{\lri^n}(s)^m} &=
			\dfrac{e(P)}{m!}.
		\end{align*}
	\end{enumerate}
\end{conj}

Part~\ref{conj-part:q-deg} of Conjecture~\ref{conj:pad} is a specialization
of~\cite[Conj.~1.11~(1.10)]{Voll/19} (taking into account the strong uniformity
established in Theorem~\ref{thmabc:id-thick}), whereas~\ref{conj-part:t-deg}
specializes~\cite[Conj.~1.11~(1.9)]{Voll/19}. See also the questions of
Rossmann~\cite[Quest.~10.2]{Rossmann/18a} for the closely-related graded ideal
zeta functions. 

\begin{conj}[Topological]\label{conj:top} 
	Let $\quiv=\quiv(P)$ be a forest quiver. There is a pole of
	$\zctop{\quiv}{n}$ at $s=0$ of order $m$ and
	\begin{align*}
		\lim_{s\to 0} \dfrac{\zctop{\quiv}{n}}{\zeta_{\lri^n}^{\mathrm{top}}(s)^m} &= \dfrac{e(P)}{m!}. 
	\end{align*}
\end{conj}

We note that Conjectures~\ref{conj:pad}\ref{conj-part:pad-alg-residue}
and~\ref{conj:top} specializations of related conjectures by
Rossmann~\cite[Conjs.~IV]{Rossmann:top-zf}.
Conjectures~\ref{conj:pad}\ref{conj-part:pad-alg-residue} and~\ref{conj:top}
seem to suggest that passing to the topological zeta function from the local one
does not change the properties of the pole at $s=0$. As Example~\ref{exa:poles}
shows, this is not true of all poles of the local zeta function. 

\begin{conj}\label{conj:pole-gap}
	Let $\quiv=\quiv(P)$ be a tree quiver. If $n\geq 2$, then
	$\zc{\quiv}{n}{\lri}$ has a simple pole at $s=1/m$. Furthermore, there is no
	pole of $\zc{\quiv}{n}{\lri}$ with real part strictly between $0$ and $1/m$.
\end{conj}

It is clear by Example~\ref{ex:n=1} and~\cite[Thm.~3.15.13]{Stanley:Vol1} that
Conjectures~\ref{conj:pad} and~\ref{conj:top} hold in the case $n=1$.
Additionally, Conjectures~\ref{conj:pad} and~\ref{conj:top} reduce to the
graphical tree case by multiplicativity. The number of graphical tree posets up
to isomorphism is given in Table~\ref{tab:small-forests} for cardinalities $m$
at most $13$. See~\cite{OEIS:A000238} for additional values. 

We have verified Conjectures~\ref{conj:pad},~\ref{conj:top},
and~\ref{conj:pole-gap} for all pairs $(P,n)$ with $m=\# P$ as indicated in the
``verification matrix'' in Figure~\ref{fig:verified}. Because the topological
zeta function is easier to compute, we have more evidence for
Conjecture~\ref{conj:top} than for Conjectures~\ref{conj:pad}
and~\ref{conj:pole-gap}. Note that Example~\ref{ex:chain} covers $m\in \{1,2\}$
for all $n\in\N$. A matrix is displayed in Figure~\ref{fig:verified} whose $(m,n)$-entry indicates whether 
\begin{itemize}
	\item[(B):] both the local and
	topological zeta functions satisfy 
	Conjectures~\ref{conj:pad},~\ref{conj:top}, and~\ref{conj:pole-gap} or
	\item[(T):] just the topological zeta function is known to satisfy
	Conjecture~\ref{conj:top} 
\end{itemize}
for all forest quivers on $m$ vertices.

\begin{table}[h]
	\begin{tabular}{r|ccccccccccc}
		$m$ & $3$ & $4$ & $5$ & $6$ & $7$ & $8$ & $9$ & $10$ & $11$ & $12$ & $13$ \\ \hline \\[-1em]
		count & $3$ & $8$ & $27$ & $91$ & $350$ & $1376$ & $5743$ & $24635$ & $108968$ & $492180$ & $2266502$ 
	\end{tabular}
	\caption{Numbers of graphical tree posets up to isomorphism}
	\label{tab:small-forests}
\end{table}

\begin{figure}[h]
	\centering
	\begin{tabular}{r|ccccccccc}
		$m\,\setminus\,n$ & $2$ & $3$ & $4$ & $5$ & $6$ & $7$ & $8$ & $9$ & $10$ \\ \hline \\[-1em]
		$3$ & B & B & B & B & B & B & B & B & B \\
		$4$ & B & B & B & B & B & B & B & B & B \\
		$5$ & B & B & B & B & B & B & B & B & B \\
		$6$ & B & B & B & B & B & T & T & T & T \\ 
		$7$ & B & B & B & T & T & T & T & T & T \\ 
		$8$ & B & B & T & T & T & T & T \\ 
		$9$ & B & T & T & T & T & T \\
		$10$ & B & T & T & T & T \\
		$11$ & B & T & T \\
		$12$ & T \\
		$13$ & T
	\end{tabular}
	\caption{Verification matrix related to Conjectures~\ref{conj:pad},~\ref{conj:top}, and~\ref{conj:pole-gap}}
	\label{fig:verified}
\end{figure}

We have an online, interactive database hosted at 
\begin{center}
	\url{https://joshmaglione.com/IdThickApp},
\end{center}
where one can survey and visualize a portion of the full database alluded to in
Figure~\ref{fig:verified} for $(m,n)\in [8]\times [3]$.

Thanks to the proof of the functional equation by the first and third
author~\cite{LV/23} for arbitrary quivers, see also~\cite{Voll/19}, we know of a
large class of graphical forest posets that satisfy the conjectured degrees. 

\begin{prop}
	If $P$ satisfies the $\delta$-chain condition, then
	parts~\ref{conj-part:q-deg} and~\ref{conj-part:t-deg} of
	Conjecture~\ref{conj:pad} hold.
\end{prop}

\begin{proof}
	This follows from~\cite[Sec.~3.1]{LV/23} and~\cite[Thm.~1.7
	\&~Cor.~1.8]{LV/23} that parts~\ref{conj-part:q-deg} and~\ref{conj-part:t-deg}
	of Conjecture~\ref{conj:pad} hold for all but finitely many primes. The
	proposition follows from the strong uniformity of Theorem~\ref{thmabc:id-thick}.
\end{proof}

\section{Examples and formulae}\label{sec:examples}
We collect a number of example illustrating the notions and results of this
article. Many more examples can be computed with a publicly available
SageMath~\cite{sagemath} package~\cite{IdThick} developed by the second author. 

\begin{ex}[$n=1$]\label{ex:n=1}
	Let $P$ be a graphical forest poset, and let $\quiv = \quiv(P)$.
	From~\eqref{eqn:G-fundamental} we have
	\begin{align*}
		\zc{\quiv}{1}{\lri} = \mathrm{G}_P(q^{-s}) &= \dfrac{\sum_{w\in
				\mathbb{L}(P)} q^{-\maj(w)s}}{\prod_{i=1}^m(1 - q^{-is})} .
	\end{align*}
	The topological analog is
	\begin{align*}
		\zctop{\quiv}{1} &= \dfrac{e(P)}{m! s^m} .
	\end{align*}
\end{ex}

The zeta functions in the following two examples can be written in terms of the
submodule zeta function $\zeta_{\lri^n}$ for $\lri^n$, see~\eqref{eqn:ZF-o^n}.

\begin{ex}[Chain]\label{ex:chain}
	Let $\mathsf{P}_m$ be the path quiver (cf.~Section~\ref{sec:smooth}) and
	$\lri$ a cDVR.  Choose a sublattice $\Lambda_1\leq \lri^n$ at the sink.
	Since the quiver maps of the $\lri^n$-id-thick representation of
	$\mathsf{P}_m$ are identities, the full pre-image of $\Lambda_1$ is
	$\Lambda_1$, which is isomorphic to~$\lri^n$. We need $\Lambda_{i+1}\leq
	\Lambda_i$ for each $i\in [m-1]$, so
	\begin{align*}
		\zf{\mathsf{P}_m}{n}{\lri} &= \sum_{\Lambda_m\leq\cdots\leq \Lambda_1\leq \lri^n} \prod_{i=1}^m \left|\lri^n : \Lambda_i \right|^{-s_i} \\
		&= \sum_{\Lambda_{m-1}\leq\cdots\leq \Lambda_1\leq \lri^n} \prod_{i=1}^{m-1} \left|\lri^n : \Lambda_i \right|^{-s_i} \left| \lri^n : \Lambda_{m-1} \right|^{-s_m}\!\!\!\!\sum_{\Lambda_m\leq \Lambda_{m-1}}\!\! \left|\Lambda_{m-1} : \Lambda_m \right|^{-s_m} \\
		&= \localplain{\mathsf{P}_{m-1}}{n}{\lri}(s_1,\dots, s_{m-1} + s_m) \zeta_{\lri^n}(s_m) \\ 
		&= \prod_{i=1}^m \zeta_{\lri^n}(s_i + s_{i+1} + \cdots + s_m) .
	\end{align*}
\end{ex}

\begin{ex}[Dual star quivers]\label{ex:star}
	Let $\mathsf{S}_{m}^*$ be the dual star quiver with vertices $[m-1]_0$ and
	arrows $i\to 0$ for all $i\in [m-1]$. See Figure~\ref{fig:dual.star} for
	$\mathsf{S}_{4}^*$. Arguing as in Example~\ref{ex:chain}, one obtains the
	following multivariate analog of~\cite[Prop.~3.9]{LV/23}:
	\begin{align*}
		\zf{\mathsf{S}_m^*}{n}{\lri} &= \zeta_{\lri^n}(s_0+s_1+\cdots + s_{m-1})\prod_{i=1}^{m-1}\zeta_{\lri^n}(s_{i}). 
	\end{align*}
	
	\begin{figure}[htb!]
		\centering
		\begin{tikzpicture}
			\node[circle, fill=black, inner sep=1.75pt, outer sep=2pt] (a) {};
			\node[circle, fill=black, inner sep=1.75pt, outer sep=2pt] (b) [below left of=a] {};
			\node[circle, fill=black, inner sep=1.75pt, outer sep=2pt] (c) [below right of=a] {};
			\node[circle, fill=black, inner sep=1.75pt, outer sep=2pt] (d) [above of=a] {};  
			
			\draw[-stealth, line width=1pt] (b) -- (a);
			\draw[-stealth, line width=1pt] (c) -- (a);
			\draw[-stealth, line width=1pt] (d) -- (a);
			\node[above right=-4pt and -1pt of a] {$0$};
			\node[left=-2pt of b] {$1$};
			\node[right=-2pt of c] {$2$};
			\node[right=-2pt of d] {$3$};
		\end{tikzpicture}
		\caption{The dual star quiver $\mathsf{S}_4^*$}
		\label{fig:dual.star}
	\end{figure}
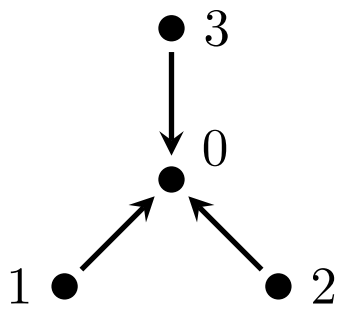
	Similar considerations yield multivariate generalizations of the
	representation zeta functions associated with id-thick representations of
	the star quivers $\mathsf{S}_m$, obtained from $\mathsf{S}_m^*$ by reversing
	all arrows, in \cite[Sec.~3.2]{LV/23}.
\end{ex}

\begin{ex}\label{exa:poles}
	Consider the following $\mathsf{A}_4$-quiver $\quiv$: 
	\begin{center}
		\begin{tikzpicture}
			\node[circle, fill=black, inner sep=1.75pt, outer sep=2pt] (p1) at (0,0) {};
			\node[circle, fill=black, inner sep=1.75pt, outer sep=2pt] (p2) at (-1,0) {};
			\node[circle, fill=black, inner sep=1.75pt, outer sep=2pt] (p3) at (1,0) {};
			\node[circle, fill=black, inner sep=1.75pt, outer sep=2pt] (p4) at (2,0) {};
			
			\draw[-stealth, line width=1pt] (p1) -- (p2);
			\draw[-stealth, line width=1pt] (p1) -- (p3);
			\draw[-stealth, line width=1pt] (p3) -- (p4);
		\end{tikzpicture}
	\end{center}
	A calculation shows that the local zeta function for $n=3$ is
	\begin{align*}
		\zc{\quiv}{3}{\lri} &= \dfrac{N_{\quiv,3}(q, q^{-s})}{D_{\quiv, 3}(q,
			q^{-s})},
	\end{align*}
	where 
	\begin{align*}
		N_{\quiv, 3}(x, y) &= 1 + y^2 + xy^2 + y^3 + xy^3 + xy^5 - xy^6 - x^2y^6 - xy^7 - x^2y^7 - xy^8 \\
		&\quad - x^3y^7 - 2x^2y^8 - xy^9 - x^3y^8 - 2x^2y^9 + xy^{10} - x^2y^{11} - x^4y^{10} \\
		&\quad + x^4y^{11} + x^3y^{12} + x^2y^{13} + x^4y^{12} + x^3y^{13} + x^4y^{13} + x^4y^{14}, \\
		D_{\quiv, 3}(x, y) &= (1 - y)(1 - xy)(1 - y^2)(1 - x^2y)(1 - xy^2)(1 - y^3)(1 - x^2y^2)^2\\
		&\quad \times {\color{blue} (1 - xy^3)}(1 - y^4)(1 - x^2y^3)^2(1 - xy^4)(1 - x^2y^4) .
	\end{align*}
	The topological zeta function is 
	\begin{align*}
		\zctop{\quiv}{3}  &= \dfrac{9s-2}{32s^4(s-1)^3(s-2)(2s-1)^2(3s-2)^2(4s-1)} . 
	\end{align*}
	The topological zeta function does not have a pole at $s=1/3$. In
	contrast, as $N_{\quiv, 3}(q, q^{-1/3}) \neq 0$, the local zeta function
	has a pole (and hence infinitely many) with
	$\mathfrak{R}(s)=1/3$. Note the relevant factor in the expression
	for $D_{\quiv, 3}(x, y)$ colored in blue.
\end{ex}

\subsection{Forest posets}

Recall that a forest poset is one where every element is covered by at
most one other element. Chain and dual-star posets are examples of
forest posets, and Examples~\ref{ex:chain} and~\ref{ex:star}
illustrate a general property of the associated representation zeta
functions: they are products of local Dedekind zeta functions.

\begin{prop}\label{prop:forest}
	If $P$ is a forest poset, then we have
	\begin{align*}
		\zf{\quiv(P)}{n}{\lri} &= \prod_{x\in P}\zeta_{\lri^n}\left(\sum_{y\leq x} s_y\right) . 
	\end{align*}
\end{prop}

\begin{proof}
 Let $z\in P$ be minimal and covered by $y\in P$. Thus, $z$ is
 uniquely covered by $y$. Let $P^-=P\setminus\{z\}$. The surjection
	\begin{align*}
		\psi : &\mathcal{L}_{P}(\lri^n) \longrightarrow \mathcal{L}_{P^-}(\lri^n), & \left(\Lambda_x\right)_{x\in P} \longmapsto \left(\Lambda_x\right)_{x\in P^-},
	\end{align*}
	has fibers in bijection with $\{M\leq \Lambda_y~|~ |\Lambda_y:M|<\infty\}$.
	Since $P$ is a forest poset, 
	\begin{align*}
		\zf{\quiv(P)}{n}{\lri} &= \sum_{\Lambda\in \mathcal{L}_P(\lri^n)} \prod_{x\in P} \left| \lri^n : \Lambda_x \right|^{-s_x} \\
		&= \sum_{\Lambda\in \mathcal{L}_P(\lri^n)} \left(\prod_{x\in P^{-}} \left| \lri^n : \Lambda_x \right|^{-s_x}\right) \left| \lri^n : \Lambda_y \right|^{-s_z}\left| \Lambda_y : \Lambda_z \right|^{-s_z} \\
		&= \sum_{\Lambda\in \mathcal{L}_{P^{-}}(\lri^n)} \left(\prod_{x\in P^{-}} \left| \lri^n : \Lambda_x \right|^{-s_x}\right) \left| \lri^n : \Lambda_y \right|^{-s_z} \zeta_{\Lambda_y}(s_z) \\
		&= \localplain{\quiv(P^{-})}{n}{\lri}(\bm{s}^-)\zeta_{\lri^n}(s_z) ,
	\end{align*}
	where $\bm{s}^{-}=(s_x^{-})_{x\in P^-}$ with $s_y^-=s_y + s_z$ and
	$s_x^-=s_x$ for $x\in P^{-}\setminus\{y\}$. Thus, by repeating the above
	argument until $P^-=\varnothing$, we obtain the formula in the statement of
	the proposition. 
\end{proof}

\subsection{A recursive formula for the forest $P$-Igusa functions}\label{sec:rec.forest.Pig}
We give a recursive formula for the forest $P$-Igusa function
$\PI{P}{n}$ of degree~$n$. Formulated in the same
style as the flag Hilbert--Poincar\'e series~\cite[Lem.~2.2]{MV:fHP},
it has computational advantages over the formula in
Definition~\ref{def:P-Igusa}. For a fixed poset $P$ and $n\in \N$, we
write $\hat{0}=(n,\dots, n)\in L(P,n)$ and $\hat{1} = (0,\dots,0)$,
which is not contained in~$L(P,n)$. For $v\in L(P,n)$, write
\begin{align*}
	\mathscr{F}_{P,n}^+(v) &= \{u\in L(P,n)\setminus\{v\} ~|~ v\trianglelefteq u\}
\end{align*}
for the upwards closed set in $L(P,n)$ strictly above $v$. For $u\trianglelefteq
v$ in $L(P,n)\cup\{\hat{1}\}$ and some distinguished set $D\subseteq P$, define
\begin{align*}
	B_{u,v}(Y) &= \prod_{x\in D}\binom{u_x}{v_x}_Y\prod_{y\in N^-(x)} \binom{u_{n_x(y)} - v_y}{u_y - v_y}_Y \prod_{z\in N^+(x)} \binom{u_z - v_{n_x(z)}}{v_z - v_{n_x(z)}}_Y . 
\end{align*}
For $u\in L(P,n)$, we define
\begin{align*}
	\Igusaplain{P}{n}^u(Y, \bm{T}) &= \dfrac{1}{1-T_u}\left(B_{u,\hat{1}}(Y) + \sum_{v\in \mathscr{F}_{P,n}^+(u)} B_{u,v}(Y)T_v \cdot \Igusaplain{P}{n}^v(Y,\bm{T})\right) .
\end{align*}
If $u\in L(P,n)$ is maximal, then $\Igusaplain{P}{n}^u(Y, \bm{T}) =
B_{u,\hat{1}}(Y)/(1 - T_u)$.

\begin{prop}\label{prop:recursion}
	For $P$ a graphical forest poset we have
	\begin{align*}
		\PI{P}{n} &= \Igusaplain{P}{n}^{\hat{0}}(Y,\bm{T}) = \dfrac{1}{1-T_{\hat{0}}} \left(1 + \sum_{v\in \mathscr{F}_{P,n}^+(\hat{0})} B_{\hat{0},v}(Y)T_v \cdot \Igusaplain{P}{n}^v(Y,\bm{T}) \right) .
	\end{align*}
\end{prop}

\begin{proof}
	First we show that for $C\in\Delta(L(P,n))$ with terms $v^{(1)}
	\trianglelefteq \cdots \trianglelefteq v^{(\ell)}$, 
	\begin{align}\label{eqn:mult-Phi}
		\Phi_C(Y) &= \prod_{i=0}^{\ell} B_{v^{(i)},v^{(i+1)}}(Y) ,
	\end{align}
	where $v^{(0)} = \hat{0}$ and $v^{(\ell+1)} = \hat{1}$. For this, we may
	assume $P$ to be a tree with $D=\{x\} \subseteq P$. Thus, $\Phi_C(Y)$ has
	three main factors:
	\begin{align*}
		\binom{n}{\left\{v_x^{(1)},\dots, v_x^{(\ell)}\right\}}_Y &= \prod_{i=0}^{\ell}\binom{v_x^{(i)}}{v_x^{(i+1)}}_Y, \\
		\mathsf{In}(Y) &= \prod_{y\in N^-(x)}\prod_{i=0}^\ell \binom{v_{n_x(y)}^{(i)} - v_y^{(i+1)}}{v_y^{(i)} - v_y^{(i+1)}}_Y, \\
		\mathsf{Out}(Y) &= \prod_{z\in N^+(x)} \prod_{i=1}^{\ell+1} \binom{v_z^{(i-1)} - v_{n_x(z)}^{(i)}}{v_z^{(i)} - v_{n_x(z)}^{(i)}}_Y . 
	\end{align*}
	Hence,~\eqref{eqn:mult-Phi} holds. The equation also implies that $\Phi_{C}(Y)
	= \Phi_{C\cup \{\hat{0}\}}(Y)$, so
	\begin{align*}
		\PI{P}{n} &= \dfrac{1}{1 - T_{\hat{0}}} \left(\sum_{C\in\Delta(\mathscr{F}_{P,n}^+(\hat{0}))} \Phi_{C} \prod_{v\in C} \dfrac{T_v}{1 - T_v} \right) = \Igusaplain{P}{n}^{\hat{0}}(Y,\bm{T}),
	\end{align*} 
	as needed.
\end{proof}

Topological forest $P$-Igusa functions allow for recursive formulae
similar to those in Proposition~\ref{prop:recursion}.

\subsection*{AI Declaration}

We used ChatGPT 5.5 to proofread the proof of
Proposition~\ref{prop:smooth-example} and Opus 5 \& 5.5 to optimize software we
developed in~\cite{IdThick} to verify the conjectures in Section~\ref{sec:conjectures} for small
$(m,n)$. This includes the software running the online, interactive database at
\url{https://joshmaglione.com/IdThickApp}.

\subsection*{Acknowledgements}

We thank Tobias Rossmann for insightful discussions. This research was
supported by the Deutsche Forschungsgemeinschaft (DFG, German Research
Foundation) – Project-ID 491392403 – TRR~358 and the National Research
Foundation of Korea(NRF) grant funded by the Korea government (MSIT)
(RS-2026-25488583).

\bibliography{bibliography} \bibliographystyle{abbrv}

\begin{thebibliography}{10}

\bibitem{BW/91}
A.~Bj\"orner and M.~L. Wachs.
\newblock Permutation statistics and linear extensions of posets.
\newblock {\em J. Combin. Theory Ser. A}, 58(1):85--114, 1991.

\bibitem{Butler/94}
L.~M. Butler.
\newblock Subgroup lattices and symmetric functions.
\newblock {\em Mem. Amer. Math. Soc.}, 112(539):vi+160, 1994.

\bibitem{CR/08}
P.~Caldero and M.~Reineke.
\newblock On the quiver {G}rassmannian in the acyclic case.
\newblock {\em J. Pure Appl. Algebra}, 212(11):2369--2380, 2008.

\bibitem{CMR/25}
A.~Carnevale, V.~D. Moustakas, and T.~Rossmann.
\newblock Coloured shuffle compatibility, {H}adamard products, and ask zeta
  functions.
\newblock {\em Bull. Lond. Math. Soc.}, 57(7):2132--2154, 2025.

\bibitem{CSV/24}
A.~Carnevale, M.~M. Schein, and C.~Voll.
\newblock Generalized {I}gusa functions and ideal growth in nilpotent {L}ie
  rings.
\newblock {\em Algebra Number Theory}, 18(3):537--582, 2024.

\bibitem{IEFR/21}
G.~Cerulli~Irelli, F.~Esposito, H.~Franzen, and M.~Reineke.
\newblock Cell decompositions and algebraicity of cohomology for quiver
  {G}rassmannians.
\newblock {\em Adv. Math.}, 379:Paper No. 107544, 47, 2021.

\bibitem{C-B/24}
W.~Crawley-Boevey.
\newblock Rigid integral representations of quivers over arbitrary commutative
  rings.
\newblock {\em Ann. Represent. Theory}, 1(3):375--384, 2024.

\bibitem{DL:top-zf}
J.~Denef and F.~Loeser.
\newblock Caract\'{e}ristiques d'{E}uler-{P}oincar\'{e}, fonctions z\^{e}ta
  locales et modifications analytiques.
\newblock {\em J. Amer. Math. Soc.}, 5(4):705--720, 1992.

\bibitem{DBMS/25}
G.~Dorpalen-Barry, J.~Maglione, and C.~Stump.
\newblock The {P}oincar\'e-extended {$\bold{ab}$}-index.
\newblock {\em J. Lond. Math. Soc. (2)}, 111(1):Paper No. e70054, 33, 2025.
\newblock With an appendix by Ricky Ini Liu.

\bibitem{dSG/00}
M.~du~Sautoy and F.~Grunewald.
\newblock Analytic properties of zeta functions and subgroup growth.
\newblock {\em Ann. of Math. (2)}, 152(3):793--833, 2000.

\bibitem{Evseev/09}
A.~Evseev.
\newblock Reduced zeta functions of {L}ie algebras.
\newblock {\em J. Reine Angew. Math.}, 633:197--211, 2009.

\bibitem{FR/12}
V.~F\'eray and V.~Reiner.
\newblock {$P$}-partitions revisited.
\newblock {\em J. Commut. Algebra}, 4(1):101--152, 2012.

\bibitem{HRV/08}
T.~Hausel and F.~Rodriguez-Villegas.
\newblock Mixed {H}odge polynomials of character varieties.
\newblock {\em Invent. Math.}, 174(3):555--624, 2008.
\newblock With an appendix by Nicholas M. Katz.

\bibitem{Igusa/74}
J.-i. Igusa.
\newblock Complex powers and asymptotic expansions. {I}. {F}unctions of certain
  types.
\newblock {\em J. Reine Angew. Math.}, 268/269:110--130, 1974.

\bibitem{LV/18}
S.~Lee and C.~Voll.
\newblock Enumerating graded ideals in graded rings associated to free
  nilpotent lie rings.
\newblock {\em Mathematische Zeitschrift}, 290(3-4):1249--1276, May 2018.

\bibitem{LV/23}
S.~Lee and C.~Voll.
\newblock Zeta functions of integral nilpotent quiver representations.
\newblock {\em Int. Math. Res. Not. IMRN}, (4):3460--3515, 2023.

\bibitem{Lorscheid/16}
O.~Lorscheid.
\newblock A blueprinted view on {$\Bbb F_1$}-geometry.
\newblock In {\em Absolute arithmetic and {$\Bbb F_{1}$}-geometry}, pages
  161--219. Eur. Math. Soc., Z\"urich, 2016.

\bibitem{IdThick}
J.~Maglione.
\newblock {I}d{T}hick, version 1.0, 2026.
\newblock \url{https://github.com/joshmaglione/idthick}.

\bibitem{MV:fHP}
J.~Maglione and C.~Voll.
\newblock Flag {H}ilbert-{P}oincar\'e{} series and {I}gusa zeta functions of
  hyperplane arrangements.
\newblock {\em Israel J. Math.}, 264(1):177--233, 2024.

\bibitem{MV2}
J.~Maglione and C.~Voll.
\newblock {H}all--{L}ittlewood polynomials, affine {S}chubert series, and
  lattice enumeration, 2025.
\newblock \href{https://arxiv.org/abs/2410.08075}{\texttt{arXiv:2410.08075}}.

\bibitem{R/13}
M.~Reineke.
\newblock Every projective variety is a quiver {G}rassmannian.
\newblock {\em Algebr. Represent. Theory}, 16(5):1313--1314, 2013.

\bibitem{Rossmann:top-zf}
T.~Rossmann.
\newblock Computing topological zeta functions of groups, algebras, and
  modules, {I}.
\newblock {\em Proc. Lond. Math. Soc. (3)}, 110(5):1099--1134, 2015.

\bibitem{Rossmann/18a}
T.~Rossmann.
\newblock Computing local zeta functions of groups, algebras, and modules.
\newblock {\em Trans. Amer. Math. Soc.}, 370(7):4841--4879, 2018.

\bibitem{RossmannMFO}
T.~Rossmann.
\newblock Reduced and topological zeta functions in enumerative algebra.
\newblock {\em Oberwolfach Reports}, 22(3):2105--2108, 2025.
\newblock In: Cohomology Theories for Automorphic Forms and Enumerative
  Algebra, Report 38/2025.

\bibitem{SV1/15}
M.~M. Schein and C.~Voll.
\newblock Normal zeta functions of the {H}eisenberg groups over number
  rings~{I}: the unramified case.
\newblock {\em J. Lond. Math. Soc. (2)}, 91(1):19--46, 2015.

\bibitem{SV}
J.~Shen and C.~Voll.
\newblock Symplectic lattice counting and zeta functions of higher {H}eisenberg
  groups, 2026.
\newblock \href{https://arxiv.org/abs/2605.23003}{\texttt{arXiv:2605.23003}}.

\bibitem{OEIS:A000238}
N.~J.~A. Sloane.
\newblock {OEIS Sequence A000238}.
\newblock Accessed: 2026-09-04.

\bibitem{Stanley/86}
R.~P. Stanley.
\newblock Two poset polytopes.
\newblock {\em Discrete Comput. Geom.}, 1(1):9--23, 1986.

\bibitem{Stanley:commutative}
R.~P. Stanley.
\newblock {\em Combinatorics and commutative algebra}, volume~41 of {\em
  Progress in Mathematics}.
\newblock Birkh\"{a}user Boston, Inc., Boston, MA, second edition, 1996.

\bibitem{Stanley:Vol2}
R.~P. Stanley.
\newblock {\em Enumerative combinatorics. {V}ol. 2}, volume~62 of {\em
  Cambridge Studies in Advanced Mathematics}.
\newblock Cambridge University Press, Cambridge, 1999.

\bibitem{Stanley:Vol1}
R.~P. Stanley.
\newblock {\em Enumerative combinatorics. {V}ol. 1}, volume~49 of {\em
  Cambridge Studies in Advanced Mathematics}.
\newblock Cambridge University Press, Cambridge, second edition, 2012.

\bibitem{Szczesny/12}
M.~Szczesny.
\newblock Representations of quivers over {$\Bbb F_1$} and {H}all algebras.
\newblock {\em Int. Math. Res. Not. IMRN}, (10):2377--2404, 2012.

\bibitem{sagemath}
{The Sage Developers}.
\newblock {\em {S}ageMath, the {S}age {M}athematics {S}oftware {S}ystem
  ({V}ersion 10.9)}, 2026.
\newblock \texttt{\url{https://www.sagemath.org}}.

\bibitem{Vakil/25}
R.~Vakil.
\newblock {\em The rising sea---foundations of algebraic geometry}.
\newblock Princeton University Press, Princeton, NJ, [2025] \copyright 2025.

\bibitem{Vantomme/23}
M.~Vantomme.
\newblock {\em Combinatorial Submodule and Subalgebra Zeta Functions}.
\newblock 2023.
\newblock Thesis (Ph.D.)--Bielefeld University.

\bibitem{Voll/10}
C.~Voll.
\newblock Functional equations for zeta functions of groups and rings.
\newblock {\em Ann. of Math. (2)}, 172(2):1181--1218, 2010.

\bibitem{Voll/11}
C.~Voll.
\newblock A newcomer's guide to zeta functions of groups and rings.
\newblock In {\em Lectures on profinite topics in group theory}, volume~77 of
  {\em London Math. Soc. Stud. Texts}, pages 99--144. Cambridge Univ. Press,
  Cambridge, 2011.

\bibitem{Voll/19}
C.~Voll.
\newblock Local functional equations for submodule zeta functions associated to
  nilpotent algebras of endomorphisms.
\newblock {\em Int. Math. Res. Not. IMRN}, (7):2137--2176, 2019.

\end{thebibliography}

\end{document}